\documentclass[11pt]{article}
\usepackage{amsmath,amssymb,amsthm,mathtools}
\usepackage[margin=1.1in]{geometry}
\usepackage[colorlinks=true,urlcolor=blue]{hyperref}
\usepackage{booktabs,xcolor,listings,enumitem}
\newtheorem{theorem}{Theorem}[section]
\newtheorem{proposition}[theorem]{Proposition}
\newtheorem{lemma}[theorem]{Lemma}
\newtheorem{corollary}[theorem]{Corollary}
\newtheorem{conjecture}[theorem]{Conjecture}
\theoremstyle{definition}
\newtheorem{definition}[theorem]{Definition}
\newtheorem{algo}[theorem]{Algorithm}
\newtheorem{numresult}[theorem]{Numerical result}
\theoremstyle{remark}
\newtheorem{remark}[theorem]{Remark}

\newcommand{\R}{\mathbb{R}}
\newcommand{\Z}{\mathbb{Z}}
\newcommand{\Tor}{\mathbb{T}}
\newcommand{\Pm}{\mathcal{P}}
\newcommand{\Mone}{\mathcal{M}_1}
\newcommand{\Mzero}{\mathcal{M}_0}
\newcommand{\one}{\mathbf{1}}
\newcommand{\sgn}{\operatorname{sgn}}
\DeclareMathOperator{\supp}{supp}
\DeclareMathOperator{\diam}{diam}
\newcommand{\Mp}{M^{+}}
\newcommand{\Dh}{\widehat{D}}

\title{When Positivity Matters III:\\[2pt] Two Quartics and Two Sextics\\[4pt]}
\author{Steven Finch\\
MIT Sloan School of Management}
\date{\today}

\begin{document}
\maketitle

\begin{abstract}
Let $A$ be a $C^2$ simple closed curve in $\R^d$. Differentiating the distance
potential twice in arclength turns the signed equilibrium problem into a
Fredholm equation of the second kind, $2\rho+K\rho=0$, with continuous kernel
$K$. This equation always has a one-dimensional solution space. Hence the signed
maximal distance integral $M(A)$ is finite and is attained by a unique signed
measure $\rho\,ds$ with continuous density, and $\Mp(A)=M(A)$ if and only if
$\rho\ge0$.

Consequences for curves where positivity matters: a point of zero curvature
whose tangent line meets $A$ in a null set forces $\Mp(A)<M(A)$. This covers
every Fermat curve $|x|^q+|y|^q=1$ with $q>2$, in particular $x^4+y^4=1$ and
$x^6+y^6=1$, and every non-convex algebraic oval. We also give a
symmetry-reduced numerical scheme and an a posteriori certificate
$C_n\le M-\Mp$ that converges to $M-\Mp$. For $x^4+y^4=1$ and $x^6+y^6=1$ 
the certificate is positive, and $M-\Mp\approx0.0042338$ and $0.0109621$.

Consequences for curves where it does not: strict positivity of $\rho$ is
stable under $C^2$ perturbation, so every quartic and every sextic close
enough to $(x^2+y^2)^m$ has $\Mp=M$. For $x^4+x^2y^2+y^4=1$ and
$x^6+2x^4y^2+2x^2y^4+y^6=1$ the computed densities are positive, with minima
$0.010866$ and $0.058806$. This is strong numerical evidence that $\Mp=M$,
in which case the rendezvous number $r$ equals $M$. A spectrally accurate
quadrature gives $M=1.33190\,06084\,92822\,17948\ldots$ for the quartic and
$M=1.30910\,27928\,32879\,03322\ldots$ for the sextic, each to 46 decimals. 
Independently of whether $\Mp=M$, we enclose $r$ rigorously, apart
from floating-point rounding, in intervals of width $4\times10^{-9}$.
Mathematica code is included.
\end{abstract}

\tableofcontents

\section{Introduction}\label{sec:intro}

For a compact set $A\subset\R^d$, our intention is to compare two suprema of the
distance energy \cite{F}\\ $I(\nu)=\iint|x-y|\,d\nu(x)\,d\nu(y)$:
\begin{itemize}
\item $\Mp(A)$, the supremum over probability measures;
\item $M(A)$, the supremum over signed measures of total mass one.
\end{itemize}
Always $\Mp\le M$, and \emph{positivity matters} when the inequality is
strict. Part I \cite{F} proved $\Mp<M$ for convex bodies and found $\Mp<M$
numerically for the ellipses $x^2+9y^2=9$ and $x^2+25y^2=25$; Part II
\cite{F2} continued that study. Here we study smooth closed curves.

\subsection*{Main results}
\begin{enumerate}[label=(\arabic*)]
\item \emph{Existence and a positivity criterion} (Theorem~\ref{thm:exist}).
On any $C^2$ simple closed curve, $M$ is attained by a unique signed measure
$\rho\,ds$ with continuous density, and $\Mp=M$ if and only if $\rho\ge0$.
\item \emph{Flat points} (Theorem~\ref{thm:flat},
Corollaries~\ref{cor:fermat} and~\ref{cor:algebraic}). A null-tangent point of
zero curvature forces $\Mp<M$. This settles every Fermat curve with $q>2$, in
particular $x^4+y^4=1$ and $x^6+y^6=1$. It also shows that $\Mp=M$ can hold
on an algebraic oval only if the oval is strictly convex.
\item \emph{Openness} (Theorem~\ref{thm:open},
Corollary~\ref{cor:nearcircle}). The condition $\min\rho>0$ is stable under
$C^2$ perturbations. Hence every quartic and every sextic whose coefficients
are close enough to those of $(x^2+y^2)^m$ has $\Mp=M$. In particular,
ellipses close enough to circular do.
\item \emph{Rendezvous numbers} (Section~\ref{sec:rendezvous}). For every
probability measure $\mu$, $\min U_\mu\le r\le\max U_\mu$. Hence $r\le\Mp$,
and $r=M$ when $\Mp=M$. A discrete positive measure with nearly constant
potential therefore gives a rigorous enclosure of $r$.
\item \emph{Two curves with $\Mp=M$} (Section~\ref{sec:twocurves}). For
\[
Q:\ x^4+x^2y^2+y^4=1,\qquad S:\ x^6+2x^4y^2+2x^2y^4+y^6=1,
\]
every computation gives a positive density, so $\Mp=M$ and $r=M$
(numerically). We find
\[
M(Q)=1.33190\,06084\,92822\,17948\,93452\,49138\,57761\,83438\,59791\,6\ldots,
\]
\[
M(S)=1.30910\,27928\,32879\,03322\,78625\,82257\,12760\,07338\,52473\,9\ldots
\]
and the rigorous enclosures, rounded outward,
\[
1.3319006065\le r(Q)\le1.3319006107,\qquad
1.3091027913\le r(S)\le1.3091027947.
\]
\end{enumerate}
Section~\ref{sec:summary} lists which statements are theorems and which are
numerical. Appendices~\ref{app:code}--\ref{app:sextic} contain the
Mathematica code.

\section{Setting and notation}\label{sec:setting}

\subsection{Energies}
Let $A\subset\R^d$ be compact with at least two points. Write $\Pm(A)$ for the
Borel probability measures on $A$, $\Mone(A)$ for the finite signed Borel
measures on $A$ of total mass $1$, $\Mzero(A)$ for those of total mass $0$, and
$\|\nu\|=|\nu|(A)$ for total variation. For finite signed measures $\nu,\tau$
on $A$ put
\[
U_\nu(x)=\int_A|x-y|\,d\nu(y)\quad(x\in\R^d),\qquad
I(\nu,\tau)=\iint|x-y|\,d\nu(x)\,d\tau(y),\qquad I(\nu)=I(\nu,\nu).
\]
By Fubini, $I(\nu,\tau)=\int U_\nu\,d\tau=\int U_\tau\,d\nu$. Define
\[
\Mp(A)=\sup_{\mu\in\Pm(A)}I(\mu),\qquad M(A)=\sup_{\nu\in\Mone(A)}I(\nu)\in(0,\infty].
\]
Since $\Pm(A)\subset\Mone(A)$, $\Mp(A)\le M(A)$. If $a\ne b$ lie in $A$, then
$\mu=\tfrac12(\delta_a+\delta_b)$ gives $I(\mu)=|a-b|/2>0$, so $\Mp(A)>0$.
Following \cite{F} we say that \emph{positivity matters} when $\Mp(A)<M(A)$.
\pagebreak

For an isometry $g$ of $\R^d$ with $g(A)=A$ and a finite signed measure $\nu$
on $A$, the push-forward $g_*\nu$ is defined by $(g_*\nu)(B)=\nu(g^{-1}(B))$.
For a group $G$ of such isometries, $\nu$ is \emph{$G$-invariant} if $g_*\nu=\nu$
for all $g\in G$. If $\nu=\rho\,ds$ on a curve, this means $\rho(g\cdot x)=\rho(x)$
for all $g\in G$ and $x\in A$.

\subsection{Curves}
\textbf{Standing assumption (C).} $L>0$, $\Tor=\R/L\Z$, and
$\gamma:\Tor\to\R^d$ is $C^2$, injective, and unit speed: $|\gamma'|\equiv1$.
Put $A=\gamma(\Tor)$. Since $\gamma$ is a homeomorphism onto $A$, we identify
measures on $A$ with measures on $\Tor$ and write $U_\nu(s)$ for
$U_\nu(\gamma(s))$; $ds$ is arclength (Lebesgue measure on $\Tor$).

For $s,t\in\Tor$ let $h=h(s,t)\in(-L/2,L/2]$ be the representative of $s-t$.
Let $T=\gamma'$ and $k_{\max}=\max_{\Tor}|\gamma''|$. For $s\ne t$ define
\[
f(s,t)=|\gamma(s)-\gamma(t)|,\qquad u=\frac{\gamma(s)-\gamma(t)}{f},\qquad
c=T(s)\cdot u,
\]
\begin{equation}\label{eq:K}
K(s,t)=\frac{1-c^2}{f}+\gamma''(s)\cdot u.
\end{equation}
Note that $f>0$ for $s\ne t$ by injectivity, that $|c|\le1$, and that
$\gamma''\cdot T=\tfrac12(|T|^2)'=0$.

\subsection{The planar case}
If $d=2$ and $\gamma$ is positively oriented, let $N=JT$ where $J$ is rotation
by $+\pi/2$, let $\kappa$ be the signed curvature, $\gamma''=\kappa N$, and put
$\sigma(s,t)=-N(s)\cdot u$. Since $\{T,N\}$ is orthonormal, $c^2+\sigma^2=1$
and $\gamma''\cdot u=-\kappa\sigma$, so
\begin{equation}\label{eq:Kplanar}
K(s,t)=\frac{\sigma^2}{f}-\kappa(s)\,\sigma.
\end{equation}
If $A$ bounds a convex region, then $\kappa\ge0$, and the region lies on the
side of the tangent line at $\gamma(s)$ into which $N(s)$ points, so
$(\gamma(t)-\gamma(s))\cdot N(s)\ge0$, i.e.,\ $\sigma\ge0$.

\section{Preliminaries on distance energies}\label{sec:prelim}

The results of this section are in \cite{F} (see also \cite{Bj,Sch,SR,AS}). We
include proofs so that these notes are self-contained.

\begin{lemma}[Strict conditional negative definiteness]\label{lem:cnd}
If $\tau$ is a finite signed Borel measure on $A$ with $\tau(A)=0$, then
$I(\tau)\le0$, with equality if and only if $\tau=0$.
\end{lemma}

\begin{proof}
\emph{Step 1 (a Fourier formula for $|x|$).} For $x\in\R^d$ put
$\Phi(x)=\int_{\R^d}(1-\cos(\xi\cdot x))\,|\xi|^{-d-1}\,d\xi$. Since
$0\le1-\cos\theta\le\min(2,\theta^2/2)$, the integrand is at most
$\min(2,|\xi|^2|x|^2/2)\,|\xi|^{-d-1}$. This is integrable: near $0$ it is
$O(|\xi|^{1-d})$ and at infinity $O(|\xi|^{-d-1})$. So $\Phi(x)$ is finite.
$\Phi$ is invariant under rotations (substitute $\xi\mapsto R\xi$), and for
$x\ne0$ the substitution $\xi=\eta/|x|$ gives $\Phi(x)=|x|\,\Phi(x/|x|)$.
Hence $\Phi(x)=c_d|x|$ with $c_d=\Phi(e_1)\in(0,\infty)$. (In fact
$c_d=\pi^{(d+1)/2}/\Gamma(\tfrac{d+1}{2})$ \cite{SR}, but only $c_d>0$ matters.)

\emph{Step 2 (Fubini).} With $D=\diam A$, the function
$(\xi,x,y)\mapsto(1-\cos(\xi\cdot(x-y)))|\xi|^{-d-1}$ is dominated by
$\min(2,|\xi|^2D^2/2)|\xi|^{-d-1}$, which is integrable with respect to
$d\xi\otimes|\tau|\otimes|\tau|$. Hence
\[
I(\tau)=\frac1{c_d}\int_{\R^d}\frac{1}{|\xi|^{d+1}}
\Big(\tau(A)^2-\iint\cos(\xi\cdot(x-y))\,d\tau(x)\,d\tau(y)\Big)d\xi .
\]

\emph{Step 3.} Let $\hat\tau(\xi)=\int e^{i\xi\cdot x}\,d\tau(x)$. Since $\tau$
is real, $|\hat\tau(\xi)|^2=\hat\tau(\xi)\overline{\hat\tau(\xi)}
=\iint e^{i\xi\cdot(x-y)}\,d\tau\,d\tau$. This is real, so it equals
$\iint\cos(\xi\cdot(x-y))\,d\tau\,d\tau$. Using $\tau(A)=0$,
\[
I(\tau)=-\frac1{c_d}\int_{\R^d}\frac{|\hat\tau(\xi)|^2}{|\xi|^{d+1}}\,d\xi\le0 .
\]

\emph{Step 4.} If $I(\tau)=0$, then $\hat\tau=0$ almost everywhere. Since
$\hat\tau$ is continuous, $\hat\tau\equiv0$, so $\tau=0$ by uniqueness of
Fourier--Stieltjes transforms.
\end{proof}

\begin{lemma}[Expansion]\label{lem:expand}
For finite signed $\nu,\tau$ on $A$:
$\;I(\nu+\tau)=I(\nu)+2\int U_\nu\,d\tau+I(\tau)$.
\end{lemma}

\begin{proof}
$I$ is the quadratic form of the symmetric bilinear form $I(\cdot,\cdot)$, so
$I(\nu+\tau)=I(\nu)+2I(\nu,\tau)+I(\tau)$, and $I(\nu,\tau)=\int U_\nu\,d\tau$.
\end{proof}

\begin{lemma}[Lipschitz potentials]\label{lem:lip}
$|U_\nu(x)-U_\nu(y)|\le\|\nu\|\,|x-y|$. In particular, if $\mu\in\Pm(A)$ then
$U_\mu$ is $1$-Lipschitz.
\end{lemma}

\begin{proof}
$\big||x-z|-|y-z|\big|\le|x-y|$; integrate against $|\nu|$.
\end{proof}

\begin{lemma}[Concavity]\label{lem:concave}
If $\nu_1,\dots,\nu_m\in\Mone(A)$ and $\bar\nu=\frac1m\sum_i\nu_i$, then
$I(\bar\nu)\ge\frac1m\sum_iI(\nu_i)$, with equality iff all $\nu_i$ are equal.
\end{lemma}

\begin{proof}
Put $\tau_i=\nu_i-\bar\nu\in\Mzero(A)$, so $\sum_i\tau_i=0$. By
Lemma~\ref{lem:expand},
$I(\nu_i)=I(\bar\nu)+2\int U_{\bar\nu}\,d\tau_i+I(\tau_i)$. Averaging over $i$,
the middle terms cancel:
$\frac1m\sum_iI(\nu_i)=I(\bar\nu)+\frac1m\sum_iI(\tau_i)\le I(\bar\nu)$ by
Lemma~\ref{lem:cnd}. Equality holds iff every $\tau_i=0$.
\end{proof}

\begin{proposition}[Existence, uniqueness, Bj\"orck conditions]\label{prop:bjorck}
\leavevmode
\begin{enumerate}[label=(\alph*)]
\item There is a unique $\mu_0\in\Pm(A)$ with $I(\mu_0)=\Mp(A)$.
\item A measure $\mu\in\Pm(A)$ equals $\mu_0$ iff $U_\mu\le I(\mu)$ on $A$ and
$U_\mu=I(\mu)$ on $\supp\mu$.
\end{enumerate}
In particular, $U_{\mu_0}\le\Mp(A)$ on $A$ and $\sup_AU_{\mu_0}=\Mp(A)$.
\end{proposition}

\begin{proof}
\emph{Existence.} $\Pm(A)$ is weak-$*$ compact. If $\mu_k\to\mu$ weak-$*$, then
$\mu_k\otimes\mu_k\to\mu\otimes\mu$ weak-$*$ on $A\times A$. Indeed, this holds
for test functions $\phi(x)\psi(y)$, hence for their finite sums, which are
uniformly dense in $C(A\times A)$ by Stone--Weierstrass, and the masses are
uniformly bounded. Since $|x-y|\in C(A\times A)$, $I$ is weak-$*$ continuous on
$\Pm(A)$ and attains its supremum.

\emph{Uniqueness.} If $I(\mu)=I(\mu')=\Mp$ with $\mu\ne\mu'$, then by
Lemma~\ref{lem:concave}, $I(\tfrac12(\mu+\mu'))>\Mp$, which is impossible.

\emph{Necessity in (b).} Let $x\in A$ and $\varepsilon\in(0,1]$. Then
$\mu_\varepsilon=\mu_0+\varepsilon(\delta_x-\mu_0)\in\Pm(A)$, and by
Lemma~\ref{lem:expand},
\[
\Mp\ge I(\mu_\varepsilon)=\Mp+2\varepsilon\big(U_{\mu_0}(x)-\Mp\big)
+\varepsilon^2I(\delta_x-\mu_0).
\]
Divide by $\varepsilon$ and let $\varepsilon\downarrow0$ to get
$U_{\mu_0}(x)\le\Mp$. Next, $\int(\Mp-U_{\mu_0})\,d\mu_0=\Mp-I(\mu_0)=0$. The
integrand is continuous and nonnegative, so it vanishes on $\supp\mu_0$.

\emph{Sufficiency in (b).} Suppose $\mu$ satisfies the conditions with
$\lambda=I(\mu)$, and let $\mu'\in\Pm(A)$. Then $\int U_\mu\,d\mu'\le\lambda$
and $\int U_\mu\,d\mu=\lambda$, so by Lemma~\ref{lem:expand}
\[
I(\mu')=\lambda+2\Big(\int U_\mu\,d\mu'-\lambda\Big)+I(\mu'-\mu)\le\lambda,
\]
with equality only if $I(\mu'-\mu)=0$, i.e.,\ $\mu'=\mu$. Thus $\mu$ is the
maximizer, so $\mu=\mu_0$.

\emph{Last claim.} $\supp\mu_0\ne\emptyset$, so the bound $U_{\mu_0}\le\Mp$ is
attained.
\end{proof}

\begin{proposition}[Signed equilibrium {\cite[Prop.~A.6]{F}}]\label{prop:signedeq}
Suppose $\nu\in\Mone(A)$ satisfies $U_\nu\equiv\lambda$ on $A$. Then
$I(\nu')\le\lambda$ for every $\nu'\in\Mone(A)$, with equality iff $\nu'=\nu$.
Hence $M(A)=\lambda$ is attained, and only by $\nu$. Moreover, at most one
$\nu\in\Mone(A)$ has constant potential on $A$.
\end{proposition}

\begin{proof}
First, $I(\nu)=\int U_\nu\,d\nu=\lambda\,\nu(A)=\lambda$. Let $\nu'\in\Mone(A)$
and $\tau=\nu'-\nu\in\Mzero(A)$. By Lemma~\ref{lem:expand},
$I(\nu')=\lambda+2\lambda\,\tau(A)+I(\tau)=\lambda+I(\tau)\le\lambda$, with
equality iff $\tau=0$ (Lemma~\ref{lem:cnd}). If $\nu,\nu'$ both have constant
potentials $\lambda,\lambda'$, this gives $I(\nu')\le\lambda=I(\nu)$ and
$I(\nu)\le\lambda'=I(\nu')$. So equality holds, and $\nu'=\nu$.
\end{proof}

\begin{theorem}[Criterion {\cite[Thm.~3.1]{F}}]\label{thm:criterion}
$\Mp(A)=M(A)$ if and only if $U_{\mu_0}$ is constant on $A$. In that case
$\mu_0$ is the signed equilibrium measure.
\end{theorem}

\begin{proof}
($\Leftarrow$) Apply Proposition~\ref{prop:signedeq} to $\nu=\mu_0$:
$M=I(\mu_0)=\Mp$.

($\Rightarrow$) Suppose $\Mp=M$. For $\tau\in\Mzero(A)$ and $\varepsilon\in\R$,
$\mu_0+\varepsilon\tau\in\Mone(A)$, so
$I(\mu_0)+2\varepsilon\int U_{\mu_0}d\tau+\varepsilon^2I(\tau)\le M=I(\mu_0)$.
This holds for both signs of $\varepsilon$, so dividing by $|\varepsilon|$ and
letting $\varepsilon\to0^\pm$ gives $\int U_{\mu_0}\,d\tau=0$. Taking
$\tau=\delta_x-\delta_y$ gives $U_{\mu_0}(x)=U_{\mu_0}(y)$ for all $x,y\in A$.
\end{proof}

\begin{corollary}[Symmetry]\label{cor:symmetry}
Let $G$ be a finite group of isometries of $\R^d$ with $g(A)=A$ for all
$g\in G$. Then $\mu_0$ is $G$-invariant, any signed equilibrium is
$G$-invariant, and the suprema defining $\Mp(A)$ and $M(A)$ may be taken over
$G$-invariant measures.
\end{corollary}

\begin{proof}
For an isometry $g$, $I(g_*\nu)=I(\nu)$. Given $\nu\in\Mone(A)$ (respectively
$\Pm(A)$), its symmetrization $S\nu=\frac1{|G|}\sum_gg_*\nu$ lies in the same
class and satisfies $I(S\nu)\ge I(\nu)$ by Lemma~\ref{lem:concave}. By
uniqueness, $g_*\mu_0=\mu_0$ and $g_*\nu_*=\nu_*$ for any signed
equilibrium $\nu_*$.
\end{proof}

\section{Chord-length calculus on a \texorpdfstring{$C^2$}{C2} curve}\label{sec:chord}

Assume (C) throughout this section.

\begin{lemma}[Derivatives of chord length]\label{lem:deriv}
For fixed $t$, $s\mapsto f(s,t)$ is $C^2$ on $\Tor\setminus\{t\}$, and
$\partial_sf=c$, $\partial_s^2f=K(s,t)$.
\end{lemma}

\begin{proof}
Since $f>0$ off the diagonal and $\gamma\in C^2$, $f=|\gamma(s)-\gamma(t)|$ is
$C^2$ there. Then $\partial_sf=T(s)\cdot(\gamma(s)-\gamma(t))/f=c$, and
\[
\partial_su=\frac{T}{f}-\frac{(\gamma(s)-\gamma(t))\,\partial_sf}{f^2}
=\frac{T-c\,u}{f}.
\]
Therefore
\[
\partial_s^2f=\partial_sc=\gamma''(s)\cdot u+T\cdot\frac{T-cu}{f}
=\gamma''(s)\cdot u+\frac{1-c^2}{f}=K(s,t). \qedhere
\]
\end{proof}

\begin{lemma}[Behavior near the diagonal]\label{lem:diag}
Let $C=k_{\max}/2$, and suppose $0<|h|\le 1/(2C)$ (any $h$ if $C=0$). Then
\begin{enumerate}[label=(\roman*)]
\item $\big|f-|h|\big|\le Ch^2$, and $f\ge|h|/2$;
\item $1-c^2\le4C^2h^2$;
\item $|c-\sgn h|\le4C|h|$;
\item $|K(s,t)|\le12C^2|h|$.
\end{enumerate}
Consequently, $K$ extends to a continuous function on $\Tor\times\Tor$ that
vanishes on the diagonal, and $\partial_sf(s,t)\to\pm1$ as $h\to0^\pm$.
\end{lemma}

\begin{proof}
\emph{Taylor estimate.} Put $g(r)=\gamma(s-r)$. By Taylor's formula with
integral remainder,
$\gamma(t)=g(h)=\gamma(s)-hT(s)+\int_0^h(h-r)\gamma''(s-r)\,dr$. The remainder
has norm at most $k_{\max}h^2/2=Ch^2$. Hence
\[
\Delta:=\gamma(s)-\gamma(t)-hT(s)\quad\text{satisfies}\quad|\Delta|\le Ch^2 .
\]

(i) $\big|f-|h|\big|=\big||\gamma(s)-\gamma(t)|-|hT(s)|\big|\le|\Delta|\le Ch^2$.
For $|h|\le1/(2C)$ this gives $f\ge|h|-Ch^2\ge|h|/2$.

(ii) Let $P^\perp$ be orthogonal projection onto $T(s)^\perp$. Then
$P^\perp(\gamma(s)-\gamma(t))=P^\perp\Delta$, so $f\,|P^\perp u|\le Ch^2$. Since
$|P^\perp u|^2=1-c^2$, we get $\sqrt{1-c^2}\le Ch^2/f\le2C|h|$.

(iii) We have $u-\sgn(h)T=\Delta/f+hT\,(1/f-1/|h|)$, so
\[
|u-\sgn(h)T|\le\frac{Ch^2}{f}+\frac{\big||h|-f\big|}{f}
\le2C|h|+2C|h|=4C|h| .
\]
Finally $c-\sgn h=T\cdot(u-\sgn(h)T)$.

(iv) By (i) and (ii), $(1-c^2)/f\le4C^2h^2/(|h|/2)=8C^2|h|$. Since
$\gamma''\cdot T=0$, $\gamma''\cdot u=\gamma''\cdot P^\perp u$, so
$|\gamma''\cdot u|\le k_{\max}\cdot2C|h|=4C^2|h|$. Adding gives the bound.

\emph{Continuity.} Off the diagonal, $K$ is continuous because every ingredient
is continuous and $f>0$. If $(s_k,t_k)\to(s,s)$, then by (iv),
$|K(s_k,t_k)|\le12C^2|h(s_k,t_k)|\to0$. The limit of $\partial_sf=c$ is (iii).
\end{proof}

\begin{lemma}[Key identity]\label{lem:key}
For every $t\in\Tor$ and $\psi\in C^\infty(\Tor)$,
\[
\int_\Tor f(s,t)\,\psi''(s)\,ds=2\psi(t)+\int_\Tor K(s,t)\,\psi(s)\,ds .
\]
In particular (take $\psi\equiv1$), $\int_\Tor K(s,t)\,ds=-2$ for every $t$.
\end{lemma}

\begin{proof}
Lift to the interval $(t,t+L)$ and write $g(s)=f(s,t)$. By
Lemma~\ref{lem:deriv}, $g\in C^2(t,t+L)$ with $g''=K(\cdot,t)$, which is bounded
by Lemma~\ref{lem:diag}. For small $\varepsilon>0$, integrating by parts twice
on $[t+\varepsilon,t+L-\varepsilon]$ gives
\[
\int_{t+\varepsilon}^{t+L-\varepsilon}g\psi''\,ds
=\Big[g\psi'-g'\psi\Big]_{t+\varepsilon}^{t+L-\varepsilon}
+\int_{t+\varepsilon}^{t+L-\varepsilon}K(s,t)\psi(s)\,ds .
\]
Let $\varepsilon\downarrow0$. Near $s=t^+$ we have $h=s-t\downarrow0$; near
$s=(t+L)^-$ we have $h=s-t-L\uparrow0$. Hence $g\to0$ at both ends, and by
Lemma~\ref{lem:diag}, $g'(t+\varepsilon)\to+1$ and $g'(t+L-\varepsilon)\to-1$.
Since $\psi(t+L)=\psi(t)$, the boundary term tends to
$\big(0+\psi(t)\big)-\big(0-\psi(t)\big)=2\psi(t)$. The integrals converge by
bounded convergence.
\end{proof}

\begin{proposition}[Distributional identity]\label{prop:distr}
For every finite signed measure $\nu$ on $\Tor$, put
$(K\nu)(s)=\int K(s,t)\,d\nu(t)$, a continuous function. Then, as
distributions on $\Tor$,
\[
U_\nu''=2\nu+(K\nu)\,ds .
\]
\end{proposition}

\begin{proof}
$K\nu$ is continuous because $K$ is uniformly continuous on the compact set
$\Tor\times\Tor$. For $\psi\in C^\infty(\Tor)$, Fubini (with $f$ and $K$
bounded) and Lemma~\ref{lem:key} give
\[
\langle U_\nu'',\psi\rangle=\int_\Tor U_\nu\psi''\,ds
=\int\!\Big(\int f(s,t)\psi''(s)\,ds\Big)d\nu(t)
=2\int\psi\,d\nu+\int_\Tor\psi(s)(K\nu)(s)\,ds . \qedhere
\]
\end{proof}

\section{Existence of the signed equilibrium on \texorpdfstring{$C^2$}{C2} curves}\label{sec:exist}

\begin{theorem}\label{thm:exist}
Assume (C). Define $K:C(\Tor)\to C(\Tor)$ by $(K\rho)(s)=\int_\Tor K(s,t)\rho(t)\,dt$.
\begin{enumerate}[label=(\roman*)]
\item $\ker(2I+K)$ is one-dimensional and is spanned by a unique $\rho$ with
$\int_\Tor\rho\,ds=1$.
\item $\nu_*=\rho\,ds$ has constant potential $U_{\nu_*}\equiv\lambda$ on $A$.
Hence $M(A)=\lambda<\infty$, attained uniquely by $\nu_*$.
\item Every $\nu\in\Mone(A)$ with constant potential on $A$ equals $\nu_*$.
\item $\Mp(A)=M(A)$ if and only if $\rho\ge0$ on $\Tor$, and then $\mu_0=\nu_*$.
\item If $G$ is a finite group of isometries preserving $A$, then $\nu_*$ and
$\rho$ are $G$-invariant.
\end{enumerate}
\end{theorem}

\begin{proof}
\emph{Step 1 ($K$ is compact).} The kernel is uniformly continuous on
$\Tor\times\Tor$ (Lemma~\ref{lem:diag}). Hence $K$ maps the unit ball of
$C(\Tor)$ to a bounded, equicontinuous family:
$|K\rho(s)-K\rho(s')|\le L\sup_t|K(s,t)-K(s',t)|\,\|\rho\|_\infty$. By
Arzel\`a--Ascoli, $K$ is compact.

\emph{Step 2 (the range has mean zero).} For $\rho\in C(\Tor)$, Fubini and
Lemma~\ref{lem:key} give
\[
\int_\Tor(2\rho+K\rho)\,ds=2\int\rho\,dt+\int\rho(t)\Big(\int K(s,t)\,ds\Big)dt
=2\int\rho-2\int\rho=0 .
\]
So $\operatorname{ran}(2I+K)\subseteq C_0:=\{g\in C(\Tor):\int g=0\}$, a closed
subspace of codimension $1$.

\emph{Step 3 (Riesz theory).} Since $K$ is compact, $2I+K=2(I+\tfrac12K)$ has
closed range and $\dim\ker(2I+K)=\operatorname{codim}\operatorname{ran}(2I+K)$
\cite[Ch.~3]{Kr}. By Step 2 the codimension is at least $1$, so
$\dim\ker(2I+K)\ge1$.

\emph{Step 4 (kernel elements have constant potential).} Let
$\rho\in\ker(2I+K)$ and $\nu=\rho\,ds$. By Proposition~\ref{prop:distr},
$U_\nu''=(2\rho+K\rho)\,ds=0$. Hence $V=U_\nu'$ satisfies $V'=0$, so $V\equiv a$
is constant. Also $\langle U_\nu',1\rangle=-\langle U_\nu,0\rangle=0$, so
$aL=0$, $a=0$, and $U_\nu$ is a constant $\lambda$.

\emph{Step 5 (nonzero kernel elements have nonzero mass).} If
$\rho\in\ker(2I+K)$ and $\int\rho=0$, then by Step 4,
$I(\rho\,ds)=\int U_\nu\,d\nu=\lambda\int\rho=0$. Lemma~\ref{lem:cnd} then
forces $\rho=0$.

\emph{Step 6 ($\dim\ker\le1$).} If $\rho_1,\rho_2$ are nonzero kernel elements,
then $\rho_1/\!\int\rho_1-\rho_2/\!\int\rho_2$ lies in the kernel and has mass
zero, so it vanishes by Step 5. This proves (i).

\emph{Step 7.} Normalize $\int\rho=1$. Step 4 gives (ii) via
Proposition~\ref{prop:signedeq}, and (iii) is the uniqueness statement there.
(Independently, any $\nu$ with constant potential has $U_\nu''=0$, so by
Proposition~\ref{prop:distr}, $\nu=-\tfrac12(K\nu)\,ds$ is absolutely
continuous with continuous density.)

\emph{Step 8 (iv).} If $\rho\ge0$, then $\nu_*\in\Pm(A)$, so
$M=I(\nu_*)\le\Mp\le M$. Conversely, if $\Mp=M$, then $U_{\mu_0}$ is constant by
Theorem~\ref{thm:criterion}, so $\mu_0=\nu_*$ by (iii), and hence $\rho\ge0$.

\emph{Step 9 (v).} This follows from uniqueness and Corollary~\ref{cor:symmetry}.
\end{proof}

\begin{remark}[Planar form; unit circle]\label{rem:circle}
In the plane, by \eqref{eq:Kplanar}, $\rho$ is characterized by
\[
2\rho(s)=\int_\Tor\Big(\kappa(s)\,\sigma(s,t)-\frac{\sigma(s,t)^2}{f(s,t)}\Big)\rho(t)\,dt,
\qquad\int\rho=1 .
\]
For the unit circle ($L=2\pi$), $f=2\sin(|h|/2)$ and
$K=f''=-\tfrac12\sin(|h|/2)$. Then
$\int K\,ds=-\int_0^\pi\sin(h/2)\,dh=-2$, the density is $\rho=1/(2\pi)$, and
$\lambda=\frac1{2\pi}\int_{-\pi}^{\pi}2\sin(|h|/2)\,dh=4/\pi$. This agrees with
$\Mp=M=4/\pi$ \cite{F}.
\end{remark}

\begin{remark}
Theorem~\ref{thm:exist} is the continuum analogue of the finite linear system
$Dw=\lambda\one$ of \cite{F}. Differentiating twice turns the first-kind
equation $U_\nu=\lambda$ into a second-kind equation. The jump of
$\partial_sf$ across the diagonal (from $+1$ to $-1$) produces the $2\rho$
term and forces the range of $2I+K$ into $C_0$. This contrasts with the unit
disk, where $M=\pi/2$ is not attained \cite{F}. We have not checked whether
Theorem~\ref{thm:exist} appears in the literature.
\end{remark}

\section{Flat points}\label{sec:flat}

\begin{definition}
Under (C), a parameter $s_0\in\Tor$ is a \emph{flat point} if
$\gamma''(s_0)=0$. Let $L_{s_0}=\gamma(s_0)+\R\,T(s_0)$ be its tangent line and
$Z_{s_0}=\{t\in\Tor:\gamma(t)\in L_{s_0}\}$. The flat point is
\emph{null-tangent} if $Z_{s_0}$ has Lebesgue measure zero, and
\emph{isolated-tangent} if $Z_{s_0}=\{s_0\}$. Isolated-tangent implies
null-tangent. For a strictly convex planar curve, every flat point is
isolated-tangent.
\end{definition}

\begin{lemma}\label{lem:Kflat}
Let $s_0$ be a flat point. Then $K(s_0,t)=(1-c(s_0,t)^2)/f(s_0,t)\ge0$ for all
$t\ne s_0$, with equality if and only if $t\in Z_{s_0}$. In particular, if $s_0$
is isolated-tangent, then $K(s_0,t)>0$ for all $t\ne s_0$.
\end{lemma}

\begin{proof}
Since $\gamma''(s_0)=0$, \eqref{eq:K} reduces to $(1-c^2)/f$, which is
nonnegative because $|c|\le1$. Equality means $c=\pm1$. Since
$|u|=|T(s_0)|=1$, this means $u=\pm T(s_0)$, i.e.,\ $\gamma(t)-\gamma(s_0)$ is
parallel to $T(s_0)$, i.e.,\ $t\in Z_{s_0}$.
\end{proof}

\begin{theorem}[Flat points force positivity to matter]\label{thm:flat}
If $A$ satisfies (C) and has a null-tangent flat point $s_0$, then
$\Mp(A)<M(A)$.
\end{theorem}

\begin{proof}
Suppose $\Mp=M$. By Theorem~\ref{thm:exist}(iv), the signed equilibrium density
satisfies $\rho\ge0$, $\int\rho=1$, and $\rho=-\tfrac12K\rho$. Since $\rho$ is
continuous, nonnegative and not identically zero, it is positive on some open
arc $J$. Because $Z_{s_0}$ is null, $J'=J\setminus Z_{s_0}$ has positive
length, and by Lemma~\ref{lem:Kflat}, $K(s_0,t)\rho(t)>0$ for $t\in J'$. Since
$K(s_0,\cdot)\rho\ge0$ everywhere (Lemma~\ref{lem:Kflat}, and $K(s_0,s_0)=0$),
\[
\rho(s_0)=-\frac12\int_\Tor K(s_0,t)\rho(t)\,dt
\le-\frac12\int_{J'}K(s_0,t)\rho(t)\,dt<0,
\]
contradicting $\rho\ge0$.
\end{proof}

\begin{remark}[A direct proof]
Theorem~\ref{thm:exist} is not essential here. If $\Mp=M$, then
$U_{\mu_0}\equiv\lambda$ by Theorem~\ref{thm:criterion}. So $U_{\mu_0}''=0$, and
Proposition~\ref{prop:distr} gives $\mu_0=\rho_0\,ds$ with
$\rho_0=-\frac12K\mu_0$, which is continuous. Since $\mu_0$ is absolutely
continuous, $\mu_0(Z_{s_0})=0$, so $\mu_0(\Tor\setminus Z_{s_0})=1$ and
$K(s_0,\cdot)>0$ there. Hence $\rho_0(s_0)=-\frac12\int K(s_0,t)\,d\mu_0(t)<0$.
By continuity, $\rho_0<0$ near $s_0$, contradicting $\mu_0\ge0$.
\end{remark}

\begin{corollary}[The positive optimum avoids flat points]\label{cor:support}
Assume (C), and let $J\subset\Tor$ be an open arc with $J\subseteq\supp\mu_0$.
Then $\mu_0|_J=\rho_J\,ds$, where $\rho_J(s)=-\frac12\int K(s,t)\,d\mu_0(t)$ is
continuous and nonnegative on $J$. In particular, $J$ contains no
isolated-tangent flat point. In the plane, $\rho_J\ge0$ reads
\[
\kappa(s)\int\sigma(s,t)\,d\mu_0(t)\ \ge\ \int\frac{\sigma(s,t)^2}{f(s,t)}\,d\mu_0(t)
\qquad(s\in J).
\]
\end{corollary}

\begin{proof}
By Proposition~\ref{prop:bjorck}, $U_{\mu_0}=\Mp$ on $\supp\mu_0\supseteq J$. For
$\psi\in C_c^\infty(J)$, Proposition~\ref{prop:distr} gives
$0=\int U_{\mu_0}\psi''\,ds=2\int\psi\,d\mu_0+\int\psi\,K\mu_0\,ds$. So
$\mu_0|_J=\rho_J\,ds$ as distributions on $J$, hence as Radon measures on $J$.
Since $\mu_0\ge0$ and $\rho_J$ is continuous, $\rho_J\ge0$ on $J$. If
$s_0\in J$ were an isolated-tangent flat point, then $\mu_0(\{s_0\})=0$ and
$\mu_0(\Tor\setminus\{s_0\})=1$. With Lemma~\ref{lem:Kflat} this gives
$\rho_J(s_0)<0$, a contradiction.
\end{proof}

\begin{corollary}[Algebraic ovals]\label{cor:algebraic}
Let $F\in\R[x,y]$ be nonconstant, and let $A$ be a compact connected component
of $\{F=1\}$ on which $\nabla F\ne0$, oriented positively. If $\Mp(A)=M(A)$,
then $\kappa>0$ everywhere on $A$. In particular, if $A$ does not bound a convex
region, then $\Mp(A)<M(A)$.
\end{corollary}

\begin{proof}
\emph{Step 1 (regularity).} Since $\nabla F\ne0$ on $A$, the implicit function
theorem makes $A$ a compact connected one-dimensional real-analytic submanifold
of $\R^2$, i.e.,\ a real-analytic simple closed curve. Parametrized by arclength,
it satisfies (C).

\emph{Step 2 (tangent lines meet $A$ in finitely many points).} Fix $s_0$ and
put $p(\lambda)=F(\gamma(s_0)+\lambda T(s_0))-1$, a polynomial of degree at most
$\deg F$. If $p\equiv0$, then $L_{s_0}\subseteq\{F=1\}$. As $L_{s_0}$ is
connected and meets the component $A$, we would get $L_{s_0}\subseteq A$, which
is impossible because $A$ is compact. So $p$ has finitely many zeros, and since
$\gamma$ is injective, $Z_{s_0}$ is finite. Hence every flat point of $A$ is
null-tangent.

\emph{Step 3.} By Hopf's Umlaufsatz \cite{dC}, $\int_\Tor\kappa\,ds=2\pi$, so
$\kappa>0$ somewhere. If also $\kappa\le0$ somewhere, then by the intermediate
value theorem $\kappa(s_0)=0$ for some $s_0$, a null-tangent flat point by
Step~2. Theorem~\ref{thm:flat} then gives $\Mp<M$. So $\Mp=M$ forces $\kappa>0$.

\emph{Step 4.} A simple closed $C^2$ curve with $\kappa>0$ bounds a strictly
convex region \cite{dC}. So if $A$ does not bound a convex region, $\kappa>0$
fails somewhere, and $\Mp(A)<M(A)$.
\end{proof}

\begin{conjecture}[Sign pattern]\label{conj:sign}
For the Fermat curves of Section~\ref{sec:fermat} with $q>2$:
the signed equilibrium density $\rho$ is negative on an open arc around each
axis point $(\pm1,0),(0,\pm1)$; and $\supp\mu_0$ omits an open arc around each
axis point. (Neither statement follows from the results above.
Corollary~\ref{cor:support} only shows that the axis points are not interior
to $\supp\mu_0$.) Both statements are supported numerically for $q=4$ (Section~\ref{sec:expected},
$\varphi^*\approx0.35995$, $\varphi_b\approx0.57718$) and for $q=6$
(Section~\ref{sec:fermat6}, $\varphi^*\approx0.49192$, $\varphi_b\approx0.67444$).
\end{conjecture}

\section{Fermat curves}\label{sec:fermat}

For $q>1$ let $F_q=\{(x,y):|x|^q+|y|^q=1\}$, with polar parametrization
\[
\beta(\varphi)=r(\varphi)(\cos\varphi,\sin\varphi),\qquad
r(\varphi)=\big(|\cos\varphi|^q+|\sin\varphi|^q\big)^{-1/q}.
\]
Write $\ell(\varphi)=\sqrt{r^2+r'^2}$ for the speed and $\ell_{\max}=\max\ell$.
Where $r\in C^2$, the unit tangent, inward normal and curvature are
\begin{equation}\label{eq:polar}
T=\frac{(r'\cos\varphi-r\sin\varphi,\ r'\sin\varphi+r\cos\varphi)}{\ell},\quad
N=JT,\quad
\kappa=\frac{r^2+2r'^2-rr''}{\ell^3}.
\end{equation}
The dihedral group $G=D_4$ of order $8$ preserves $F_q$. It is generated by
rotation through $\pi/2$ and the reflection $(x,y)\mapsto(y,x)$, and consists
of the four rotations by multiples of $\pi/2$ and the reflections in the two
axes and the two diagonals. In polar angle it acts by $\varphi\mapsto\varphi+m\pi/2$
and $\varphi\mapsto m\pi/2-\varphi$, and $[0,\pi/4]$ is a fundamental arc. A
$D_4$-invariant measure (Section~\ref{sec:setting}) is therefore determined by
its restriction to $\beta([0,\pi/4])$. The same notation is
used for every curve in this paper given in polar form.

\begin{proposition}\label{prop:fermat}
Let $q>2$.
\begin{enumerate}[label=(\alph*)]
\item $F_q$ satisfies (C) after reparametrization by arclength. It is real
analytic if $q$ is an even integer.
\item $F_q$ is strictly convex.
\item At points with $xy\ne0$,
$\displaystyle\kappa=\frac{(q-1)|xy|^{q-2}}{(|x|^{2q-2}+|y|^{2q-2})^{3/2}}>0$.
\item $\kappa=0$ exactly at the four axis points $(\pm1,0),(0,\pm1)$, and the
tangent line at each of them meets $F_q$ only at that point.
\item $\max\kappa=(q-1)\,2^{1/q-1/2}$, attained exactly on the diagonals
$|x|=|y|$. For $q=4$ this is $3\cdot2^{-1/4}\approx2.5227$, and for $q=6$ it is
$5\cdot2^{-1/3}\approx3.9685$.
\end{enumerate}
\end{proposition}

\begin{proof}
(a) Near $\varphi=0$, $|\sin\varphi|^q$ has derivatives
$q|\sin\varphi|^{q-1}\sgn(\sin\varphi)\cos\varphi$ and a second derivative that
is continuous for $q\ge2$. The same holds near the other multiples of $\pi/2$,
and away from them everything is smooth. Since $r>0$, $\beta$ is a regular
$C^2$ curve. Arclength $\varphi\mapsto\int_0^\varphi\ell$ is $C^2$ with positive
derivative, so its inverse is $C^2$ and the unit-speed reparametrization is
$C^2$. Injectivity is clear. If $q=2p$ with $p$ an integer, then
$r=(\cos^{2p}+\sin^{2p})^{-1/(2p)}$ is analytic.

(b) The closed region bounded by $F_q$ is the unit ball of the $\ell^q$ norm,
which is strictly convex for $1<q<\infty$ (equality case of Minkowski's
inequality).

(c) In the open first quadrant, $F=x^q+y^q-1$ is smooth with $\nabla F\ne0$, and
\[
\kappa=\frac{F_y^2F_{xx}-2F_xF_yF_{xy}+F_x^2F_{yy}}{|\nabla F|^3}
=\frac{q^3(q-1)(xy)^{q-2}(x^q+y^q)}{q^3(x^{2q-2}+y^{2q-2})^{3/2}} .
\]
Use $x^q+y^q=1$, and extend to the other quadrants by symmetry.

(d) Near $\varphi=0$:
$|\cos\varphi|^q+|\sin\varphi|^q=1-\frac q2\varphi^2+o(\varphi^2)$, because
$|\sin\varphi|^q=O(|\varphi|^q)=o(\varphi^2)$ for $q>2$. So
$r=1+\frac12\varphi^2+o(\varphi^2)$, and since $r\in C^2$, $r(0)=1$, $r'(0)=0$,
$r''(0)=1$. Then \eqref{eq:polar} gives $\kappa(0)=(1+0-1)/1=0$. By symmetry
$\kappa=0$ at all four axis points, and by (c) nowhere else. The tangent line
at $(1,0)$ is $x=1$; on $F_q$, $|x|\le1$ with equality only if $y=0$.

(e) In the open first quadrant put $a=x^q$, $b=y^q$, so $a+b=1$, and
$s=1-1/q\in(\tfrac12,1)$. Then $xy=(ab)^{1/q}$ and $x^{2q-2}=a^{2s}$, so by (c),
\[
\kappa=\frac{(q-1)\,(ab)^{2s-1}}{(a^{2s}+b^{2s})^{3/2}} .
\]
Since $a+b=1$, we have $ab=\tfrac14-\big(a-\tfrac12\big)^2\le\tfrac14$, with
equality only at $a=b=\tfrac12$. Since $2s-1>0$, the numerator
$(q-1)(ab)^{2s-1}$ is increasing in $ab$, so it is maximized exactly at
$a=b=\tfrac12$, where it equals $(q-1)\,(1/4)^{2s-1}=(q-1)\,2^{2-4s}$. 
Since $t\mapsto t^{2s}$ is strictly convex ($2s>1$), Jensen's
inequality gives $a^{2s}+b^{2s}\ge2\cdot2^{-2s}$, with equality only at $a=b$.
Hence $\kappa$ is maximized exactly at $a=b$, where
$\kappa=(q-1)\,2^{2-4s}/2^{3/2-3s}=(q-1)\,2^{1/2-s}=(q-1)\,2^{1/q-1/2}$. By
symmetry the same holds in every quadrant, and by (d) the axis points, where
$\kappa=0$, are not maxima.
\end{proof}

\begin{corollary}\label{cor:fermat}
For every $q>2$, in particular for $x^4+y^4=1$ and $x^6+y^6=1$:
\begin{enumerate}[label=(\alph*)]
\item $M(F_q)$ is finite and attained by a unique, $D_4$-invariant signed
measure $\rho\,ds$ with continuous density;
\item $\Mp(F_q)<M(F_q)$.
\end{enumerate}
\end{corollary}

\begin{proof}
By Proposition~\ref{prop:fermat}, $F_q$ satisfies (C) and its flat points are
isolated-tangent, hence null-tangent. Apply Theorems~\ref{thm:exist}
and~\ref{thm:flat}.
\end{proof}

\begin{remark}
For $q=2$ (the circle), $\kappa\equiv1$ and $\Mp=M=4/\pi$. For $1<q<2$,
$\kappa\to\infty$ at the axis points and $F_q$ is not $C^2$, so neither theorem
applies; this case is open here. The solid region $\{|x|^q+|y|^q\le1\}$ is a
convex body, for which $\Mp<M$ is already known \cite{F}.
\end{remark}

\section{Curves near the circle}\label{sec:open}

The circle has $\rho\equiv1/(2\pi)>0$. We show that strict positivity of $\rho$
survives small $C^2$ perturbations, so non-circular curves with $\Mp=M$ exist.

\begin{theorem}[Openness]\label{thm:open}
Let $\Lambda$ be a compact metric space, and for $c\in\Lambda$ let
$r_c:\R/2\pi\Z\to(0,\infty)$ be $C^2$, with $(c,\varphi)\mapsto
r_c(\varphi),r_c'(\varphi),r_c''(\varphi)$ jointly continuous. Let
$A_c=\{r_c(\varphi)(\cos\varphi,\sin\varphi)\}$, with signed equilibrium
density $\rho_c$ (Theorem~\ref{thm:exist}). If $\min\rho_{c_0}>0$, then
$\Mp(A_c)=M(A_c)$ for all $c$ in a neighborhood of $c_0$.
\end{theorem}

\begin{proof}
Each $A_c$ is a radial graph, hence injective, and $C^2$ with speed
$\ell_c=\sqrt{r_c^2+r_c'^2}\ge r_c>0$; so (C) holds after reparametrization by
arclength $s=s_c(\varphi)$.

\emph{Step 1 (a common coordinate).} Put $\Tor_\varphi=\R/2\pi\Z$,
$\tilde\rho(\varphi)=\ell_c(\varphi)\,\rho(s_c(\varphi))$ and
$\tilde K_c(\varphi,\psi)=\ell_c(\varphi)\,K_c(s_c(\varphi),s_c(\psi))$. Then
$\ell_c(\varphi)\,(2\rho+K\rho)(s_c(\varphi))=2\tilde\rho(\varphi)+\int\tilde
K_c(\varphi,\psi)\tilde\rho(\psi)\,d\psi$, so $\rho\in\ker(2I+K_c)$ iff
$\tilde\rho\in\ker(2I+\tilde K_c)$. Moreover $\int\rho\,ds=\int\tilde\rho\,d\varphi$,
$\rho\ge0$ iff $\tilde\rho\ge0$, and by Lemma~\ref{lem:key}
$\int\tilde K_c(\varphi,\psi)\,d\varphi=\int K_c(s,s_c(\psi))\,ds=-2$.

\emph{Step 2 ($\tilde K$ is jointly uniformly continuous).} Let
$k^*=\max_{\Lambda\times\Tor_\varphi}|\kappa_c|$ and
$\ell^*=\max\ell_c$; both are finite since $\kappa_c,\ell_c$ are continuous
functions of $(c,r_c,r_c',r_c'')$. Off the diagonal, $\tilde K_c$ is a
continuous function of $(c,\varphi,\psi)$, being built from
$\beta_c(\varphi),\beta_c(\psi),T_c(\varphi),N_c(\varphi),\kappa_c(\varphi),
\ell_c(\varphi)$ and $f>0$. Near the diagonal, the arclength separation obeys
$|h|\le\ell^*|\varphi-\psi|$, so Lemma~\ref{lem:diag}(iv) with
$C\le k^*/2$ gives $|\tilde K_c(\varphi,\psi)|\le3k^{*2}\ell^{*2}|\varphi-\psi|$
for $|\varphi-\psi|\le1/(k^*\ell^*)$, uniformly in $c$. Hence $\tilde K$, set to
$0$ on the diagonal, is continuous on the compact set
$\Lambda\times\Tor_\varphi^2$, hence uniformly continuous, and
$\|\tilde K_c-\tilde K_{c_0}\|_\infty\to0$ as $c\to c_0$.

\emph{Step 3 (a fixed pair of spaces).} Let $X=C(\Tor_\varphi)$ and
$Y=C_0(\Tor_\varphi)\times\R$, where $C_0$ denotes the mean-zero functions, and
define $T_c\tilde\rho=\big((2I+\tilde K_c)\tilde\rho,\ \int\tilde\rho\big)$. By
Step 1, $\int(2\tilde\rho+\tilde K_c\tilde\rho)\,d\varphi=0$ (as in Step 2 of
the proof of Theorem~\ref{thm:exist}), so $T_c$ maps $X$ into $Y$. It is
injective: if $T_c\tilde\rho=0$, then $\tilde\rho$ lies in the kernel and has
mass zero, so $\tilde\rho=0$ (Step~5 of that proof). It is surjective:
$\tilde K_c$ is compact, so $\operatorname{ran}(2I+\tilde K_c)$ is closed of
codimension $\dim\ker=1$ and lies in $C_0$, hence equals $C_0$; given
$(g,m)\in Y$, solve $(2I+\tilde K_c)\tilde\rho_1=g$ and add
$(m-\int\tilde\rho_1)\tilde\rho_*$, where $\tilde\rho_*$ spans the kernel with
$\int\tilde\rho_*=1$. By the open mapping theorem, $T_c^{-1}$ is bounded.

\emph{Step 4 (continuity of the inverse).} Since
$\|T_c-T_{c_0}\|\le2\pi\|\tilde K_c-\tilde K_{c_0}\|_\infty\to0$, the Neumann
series gives $\|T_c^{-1}-T_{c_0}^{-1}\|\to0$. Hence
$\tilde\rho_c=T_c^{-1}(0,1)\to\tilde\rho_{c_0}=T_{c_0}^{-1}(0,1)$ uniformly. As
$\min\tilde\rho_{c_0}>0$ (because $\ell_{c_0}>0$), $\tilde\rho_c>0$ for $c$ near
$c_0$, and Theorem~\ref{thm:exist}(iv) gives $\Mp(A_c)=M(A_c)$.
\end{proof}

\begin{corollary}[Polynomials near $(x^2+y^2)^m$]\label{cor:nearcircle}
Let $m\ge1$, $F_0=(x^2+y^2)^m$, and give the space of real polynomials of degree
at most $2m$ any norm on coefficients. There are $\delta>0$ and a neighborhood
$V$ of $F_0$ such that for $F\in V$, $\{F=1\}\cap\{1-\delta<\|(x,y)\|<1+\delta\}$
is a single oval $A_F$, a connected component of $\{F=1\}$, and
$\Mp(A_F)=M(A_F)$. In particular this holds for all quartics ($m=2$) and all
sextics ($m=3$) with coefficients sufficiently close to those of $F_0$.
\end{corollary}

\begin{proof}
Put $G(F,r,\varphi)=F(r\cos\varphi,r\sin\varphi)-1$, a polynomial in the
coefficients of $F$, $r$, $\cos\varphi$ and $\sin\varphi$. Then
$G(F_0,r,\varphi)=r^{2m}-1$ and $\partial_rG(F_0,1,\varphi)=2m\ne0$. The
implicit function theorem at each $(F_0,1,\varphi_0)$, together with
compactness of $\Tor_\varphi$, yields $\delta>0$ and $V$ such that for $F\in V$
the equation $G=0$ has a unique solution $r=r_F(\varphi)\in(1-\delta,1+\delta)$,
real-analytic in $(F,\varphi)$, with $|r_F-1|<\delta/2$. Thus $A_F$ is
relatively open and closed in $\{F=1\}$, hence a component. Apply
Theorem~\ref{thm:open} with $\Lambda=\overline V$ (shrunk to be compact) and
$c_0=F_0$, for which $\rho\equiv1/(2\pi)$ (Remark~\ref{rem:circle}).
\end{proof}

\begin{remark}[Ellipses]\label{rem:ellipses}
The ellipse $x^2+\lambda^2y^2=1$ is $\{(x^2+\lambda^2y^2)^2=1\}$, and
$(x^2+\lambda^2y^2)^2\to F_0$ as $\lambda\to1$. By
Corollary~\ref{cor:nearcircle}, there is $\lambda_0>1$ with $\Mp=M$ for all
$1\le\lambda<\lambda_0$. On the other hand, \cite{F} found $\Mp<M$ numerically
for $\lambda=3$ and $\lambda=5$. So not every ellipse has $\Mp=M$, and,
numerically, there is a critical aspect ratio $\lambda^*\in(1,3)$; we have not
computed it.
\end{remark}

\section{Numerical verification for Fermat curves}\label{sec:numerics}

Theorem~\ref{thm:flat} already proves $\Mp(F_q)<M(F_q)$ for $q>2$. The
numerical scheme confirms this, estimates the gap, and tests
Conjecture~\ref{conj:sign}. Fix $q=2p$ with $p$ an integer, and write $A=F_q$.

\subsection{Nodes and cells}
Let $n\ge1$, $h=\pi/(4n)$, $\varphi_j=(j-\frac12)h$ and $x_j=\beta(\varphi_j)$
for $j=1,\dots,n$. Put $X_n=\{gx_j:g\in G,\ 1\le j\le n\}$.

\begin{lemma}\label{lem:orbit}
$X_n=\{\beta((k-\frac12)h):k=1,\dots,8n\}$, a set of $8n$ distinct points. The
polar cells $C_k=\beta([(k-1)h,kh))$ partition $A$, each $C_k$ contains exactly
one node, and $\diam C_k\le\ell_{\max}h=:\eta_n$.
\end{lemma}

\begin{proof}
$G$ acts on polar angles by $\varphi\mapsto\varphi+m\pi/2$ and
$\varphi\mapsto m\pi/2-\varphi$. The reflection $\varphi\mapsto\pi/2-\varphi$
sends $(j-\frac12)h$ to $((2n-j+1)-\frac12)h$, so the nodes in $[0,\pi/2]$ are
$(k-\frac12)h$ for $k=1,\dots,2n$. Rotations supply the rest. The diameter
bound holds because chord length is at most arc length, which is at most
$\ell_{\max}h$.
\end{proof}

\subsection{Symmetry reduction}
Define the $n\times n$ matrix
$\Dh_{ij}=\frac18\sum_{g\in G}|x_i-gx_j|$. It is symmetric, because
$\sum_g|x_i-gx_j|=\sum_g|g^{-1}x_i-x_j|=\sum_g|x_j-gx_i|$.

\begin{lemma}\label{lem:reduce}
Let $D$ be the distance matrix of $X_n$. For $v\in\R^n$, let $w$ be the
$G$-invariant vector on $X_n$ with $w(gx_j)=v_j/8$. Then
\[
(Dw)(gx_i)=(\Dh v)_i,\qquad w^{\mathsf T}Dw=v^{\mathsf T}\Dh v,\qquad
\one^{\mathsf T}w=\one^{\mathsf T}v .
\]
\end{lemma}

\begin{proof}
$(Dw)(gx_i)=\sum_{h,j}|gx_i-hx_j|\,v_j/8=\sum_jv_j\,\frac18\sum_h|x_i-g^{-1}hx_j|
=(\Dh v)_i$, since $h\mapsto g^{-1}h$ is a bijection of $G$. Hence
$w^{\mathsf T}Dw=\sum_{g,i}\frac{v_i}{8}(\Dh v)_i=v^{\mathsf T}\Dh v$. The mass
identity is immediate.
\end{proof}

\subsection{The discrete signed problem}
Let $M_n=M(X_n)$ and $\Mp_n=\Mp(X_n)$. Since $X_n\subset A$,
\begin{equation}\label{eq:monotone}
M_n\le M,\qquad \Mp_n\le\Mp,\qquad \Mp_n\le M_n .
\end{equation}

\begin{proposition}\label{prop:discsigned}
Let $X$ be a finite set of at least two distinct points with distance matrix
$D$.
\begin{enumerate}[label=(\alph*)]
\item $D$ is invertible.
\item $y=D^{-1}\one$ satisfies $\one^{\mathsf T}y>0$.
\item $w=y/\one^{\mathsf T}y$ is the unique maximizer of $w^{\mathsf T}Dw$
subject to $\one^{\mathsf T}w=1$, with value $M(X)=1/\one^{\mathsf T}y$ and
$Dw=M(X)\one$.
\end{enumerate}
For $X=X_n$ the maximizer is $G$-invariant. So $v^{\mathrm s}=8\,w|_{\{x_j\}}$
solves $\Dh v^{\mathrm s}=M_n\one$, $\one^{\mathsf T}v^{\mathrm s}=1$, and $\Dh$
is invertible.
\end{proposition}

\begin{proof}
Apply Section~\ref{sec:prelim} with $A=X$.

(a) Suppose $Dz=0$. If $\one^{\mathsf T}z=0$, then $z^{\mathsf T}Dz=0$ forces
$z=0$ (Lemma~\ref{lem:cnd}). If $\one^{\mathsf T}z\ne0$, then
$z/\one^{\mathsf T}z$ has constant potential $0$, so $M(X)=0$ by
Proposition~\ref{prop:signedeq}. But $M(X)\ge\Mp(X)>0$, a contradiction.

(b) $\one^{\mathsf T}y=y^{\mathsf T}Dy$. If this were $0$, then $y\ne0$ would
have mass zero and $y^{\mathsf T}Dy<0$, a contradiction. So
$w=y/\one^{\mathsf T}y$ is defined, and $Dw=(1/\one^{\mathsf T}y)\one$. By
Proposition~\ref{prop:signedeq}, $M(X)=1/\one^{\mathsf T}y$, which is positive.
This gives (b) and (c).

Invariance follows from Corollary~\ref{cor:symmetry}, and the reduced
statements from Lemma~\ref{lem:reduce}. If $\Dh v=0$, the associated invariant
$w$ satisfies $Dw=0$, so $w=0$ and $v=0$.
\end{proof}

The negative entries of $v^{\mathrm s}$ are reported as \texttt{negativeSigned}.

\subsection{The discrete positive problem}

\begin{proposition}\label{prop:discpos}
The function $v\mapsto v^{\mathsf T}\Dh v$ is strictly concave on the simplex
$\Delta_n=\{v\ge0,\ \one^{\mathsf T}v=1\}$. Its unique maximizer $v^+$ has value
$\Mp_n$ and is characterized by the KKT conditions: with
$\lambda=v^{\mathsf T}\Dh v$, $(\Dh v)_i\le\lambda$ for all $i$, and
$(\Dh v)_i=\lambda$ whenever $v_i>0$.
\end{proposition}

\begin{proof}
On the affine hull of $\Delta_n$, the quadratic part in the direction of a
mass-zero vector $z$ is $z^{\mathsf T}\Dh z=w_z^{\mathsf T}Dw_z<0$ for $z\ne0$
(Lemmas~\ref{lem:reduce} and~\ref{lem:cnd}). This gives strict concavity. The
KKT characterization is Proposition~\ref{prop:bjorck}(b) on $A=X_n$, translated
by Lemma~\ref{lem:reduce} and Corollary~\ref{cor:symmetry}.
\end{proof}

For $F\subseteq\{1,\dots,n\}$, the maximizer of $v^{\mathsf T}\Dh v$ over
$\{\one^{\mathsf T}v=1,\ v_i=0\ (i\notin F)\}$ is $v_F=y_F/\one^{\mathsf T}y_F$
with $y_F=\Dh_{FF}^{-1}\one$. This is Proposition~\ref{prop:discsigned} applied to
the $G$-orbit of $\{x_i:i\in F\}$.

\begin{algo}[Primal active set; \texttt{mplusActiveSet}]\label{alg:as}
\leavevmode
\begin{enumerate}[label=\arabic*.]
\item \emph{Warm start.} Set $F=\{1,\dots,n\}$. Repeat: compute $y_F$; if
$y_F\ge0$ stop, otherwise delete $\{i:(y_F)_i<0\}$ from $F$. Set $v=v_F$.
\item \emph{Loop.} Compute $\hat v=v_F$.
\begin{enumerate}[label=(\alph*)]
\item If $\hat v_F\ge0$: set $v=\hat v$, $\lambda=v^{\mathsf T}\Dh v$ and
$U=\Dh v$. If $\max_{i\notin F}U_i\le\lambda(1+\mathrm{tol})$, stop; the KKT
conditions hold. Otherwise add $i^*=\arg\max_{i\notin F}U_i$ to $F$.
\item Otherwise, take the largest step toward $\hat v$ that keeps $v\ge0$:
$\alpha=\min\{v_i/(v_i-\hat v_i):i\in F,\ \hat v_i<0\}$. Set
$v\leftarrow v+\alpha(\hat v-v)$ and remove the blocking indices from $F$.
\end{enumerate}
\end{enumerate}
The reduced Hessian is negative definite on every face (proof of
Proposition~\ref{prop:discpos}), so this is the standard primal active-set
method for a strictly convex QP \cite[Ch.~16]{NW}. The certificate below does
\emph{not} depend on the solver reaching optimality.
\end{algo}

\subsection{An a posteriori certificate}

\begin{proposition}[Upper bound for $\Mp$]\label{prop:upper}
For every $\mu\in\Pm(A)$, $\;\Mp(A)\le2\sup_AU_\mu-I(\mu)$, with equality when
$\mu=\mu_0$.
\end{proposition}

\begin{proof}
By Lemma~\ref{lem:expand} with $\tau=\mu_0-\mu$,
$\Mp=I(\mu_0)=I(\mu)+2\big(\int U_\mu\,d\mu_0-I(\mu)\big)+I(\mu_0-\mu)$. Bound
$\int U_\mu\,d\mu_0\le\sup_AU_\mu$, and $I(\mu_0-\mu)\le0$ by
Lemma~\ref{lem:cnd}. For $\mu=\mu_0$, $\sup U_{\mu_0}=\Mp$ by
Proposition~\ref{prop:bjorck}.
\end{proof}

\begin{lemma}[Grid bound]\label{lem:grid}
Let $\mu\in\Pm(A)$ be $G$-invariant. Let $\vartheta_k=k\pi/(4Rn)$ for
$k=0,\dots,Rn$, and let $\delta$ be at least the arclength between consecutive
points $\beta(\vartheta_k)$ (for example $\delta=\ell_{\max}\pi/(4Rn)$). Then
\[
\sup_AU_\mu\le\max_kU_\mu(\beta(\vartheta_k))+\delta/2 .
\]
\end{lemma}

\begin{proof}
$U_\mu(gx)=\int|x-g^{-1}y|\,d\mu(y)=U_\mu(x)$, and $G\cdot\beta([0,\pi/4])=A$,
so the supremum over $A$ equals the supremum over $\beta([0,\pi/4])$. Each point
of this arc is within arclength $\delta/2$, hence Euclidean distance
$\delta/2$, of some grid point, and $U_\mu$ is $1$-Lipschitz
(Lemma~\ref{lem:lip}).
\end{proof}

\begin{theorem}[Certificate]\label{thm:cert}
Let $v^{\mathrm s}$ be any vector with $\one^{\mathsf T}v^{\mathrm s}=1$, and
$v^+$ any probability vector. Put
$\mu^+_n=\sum_jv^+_j\,\frac18\sum_g\delta_{gx_j}$, and define
\[
B_n=2\Big(\max_kU_{\mu^+_n}(\beta(\vartheta_k))+\frac{\delta}{2}\Big)
-(v^+)^{\mathsf T}\Dh v^+,\qquad
C_n=(v^{\mathrm s})^{\mathsf T}\Dh v^{\mathrm s}-B_n .
\]
Then $(v^+)^{\mathsf T}\Dh v^+\le\Mp\le B_n$ and $M-\Mp\ge C_n$. In particular,
$C_n>0$ implies $\Mp<M$.
\end{theorem}

\begin{proof}
$(v^{\mathrm s})^{\mathsf T}\Dh v^{\mathrm s}=I(\nu)$ for a signed measure
$\nu\in\Mone(A)$ (Lemma~\ref{lem:reduce}), so it is at most $M$. The measure
$\mu^+_n\in\Pm(A)$ is $G$-invariant and has $I(\mu^+_n)=(v^+)^{\mathsf T}\Dh v^+$.
Apply Proposition~\ref{prop:upper} and Lemma~\ref{lem:grid}.
\end{proof}

\begin{theorem}[Convergence]\label{thm:conv}
Let $v^{\mathrm s},v^+$ be the exact discrete optimizers, and keep $R$ fixed.
With $\nu_*$ the signed equilibrium of Theorem~\ref{thm:exist} and $\eta_n$ as
in Lemma~\ref{lem:orbit}:
\begin{enumerate}[label=(\alph*)]
\item $0\le M-M_n\le2\eta_n\|\nu_*\|^2$;
\item $0\le\Mp-\Mp_n\le2\eta_n$;
\item $\mu^+_n\to\mu_0$ weak-$*$, and $U_{\mu^+_n}\to U_{\mu_0}$ uniformly on $A$;
\item $B_n\to\Mp$;
\item $C_n\to M-\Mp$. For $p\ge2$ (i.e.\ $q>2$), Corollary~\ref{cor:fermat}
gives $M-\Mp>0$, so the certificate is eventually positive, in exact
arithmetic. For $p=1$ (the circle), $M=\Mp=4/\pi$, so $C_n\to0$; indeed
$C_n\le M-\Mp=0$ for every $n$, by Theorem~\ref{thm:cert}.
\end{enumerate}
\end{theorem}

\begin{proof}
\emph{The cell projection.} For a finite signed $\nu$, let
$\Pi_n\nu=\sum_k\nu(C_k)\,\delta_{x_k}$. Then $\Pi_n\nu(A)=\nu(A)$,
$\|\Pi_n\nu\|\le\|\nu\|$, and $\Pi_n$ preserves positivity. Writing $k(x)$ for
the index with $x\in C_{k(x)}$,
\[
I(\Pi_n\nu)=\iint|x_{k(x)}-x_{k(y)}|\,d\nu(x)\,d\nu(y),\qquad
\big||x_{k(x)}-x_{k(y)}|-|x-y|\big|\le2\eta_n,
\]
so $|I(\Pi_n\nu)-I(\nu)|\le2\eta_n\|\nu\|^2$. The symmetrization
$S\Pi_n\nu=\frac18\sum_gg_*\Pi_n\nu$ is supported on $X_n$ (which is
$G$-invariant), and $I(S\Pi_n\nu)\ge I(\Pi_n\nu)$ by Lemma~\ref{lem:concave}.

(a) $M_n\ge I(S\Pi_n\nu_*)\ge I(\nu_*)-2\eta_n\|\nu_*\|^2=M-2\eta_n\|\nu_*\|^2$.
Combine with \eqref{eq:monotone}.

(b) The same argument with $\nu=\mu_0$, $\|\mu_0\|=1$.

(c) $\Pm(A)$ is weak-$*$ compact. If $\mu^+_{n_k}\to\mu^*$, then by continuity
of $I$ and (b), $I(\mu^*)=\lim\Mp_{n_k}=\Mp$, so $\mu^*=\mu_0$ by uniqueness.
Hence the whole sequence converges. The potentials converge pointwise (the
kernel $|x-\cdot|$ is continuous) and are equi-$1$-Lipschitz on the compact set
$A$, so they converge uniformly.

(d) By Lemma~\ref{lem:grid} and (c),
$\big|\max_kU_{\mu^+_n}(\beta(\vartheta_k))-\sup_AU_{\mu_0}\big|
\le\delta/2+\|U_{\mu^+_n}-U_{\mu_0}\|_\infty\to0$, and
$\sup_AU_{\mu_0}=\Mp$. Since $\delta\to0$ and $\Mp_n\to\Mp$, we get
$B_n\to2\Mp-\Mp=\Mp$.

(e) By (a), $(v^{\mathrm s})^{\mathsf T}\Dh v^{\mathrm s}=M_n\to M$, and by (d),
$B_n\to\Mp$; hence $C_n=M_n-B_n\to M-\Mp$. The sign statements follow from
Corollary~\ref{cor:fermat} for $p\ge2$, and from Remark~\ref{rem:circle} and
Theorem~\ref{thm:cert} for $p=1$.
\end{proof}

\begin{remark}[Observed versus proved rates]\label{rem:rates}
Theorem~\ref{thm:conv} proves only $O(n^{-1})$ convergence. In every
computation in this paper, $M_n$, $\Mp_n$ and the nodal densities converge like
$n^{-2}$ (Section~\ref{sec:expected} and Section~\ref{sec:twocurves}), as
midpoint quadrature of a continuous density would suggest. We use $n^{-2}$
Richardson extrapolation on this empirical basis only; the rate is not proved.
\end{remark}

\begin{remark}
Floating-point rounding is not controlled. A fully computer-assisted proof
would evaluate $C_n$ in interval arithmetic. Since Theorem~\ref{thm:flat}
already proves $\Mp<M$, the numerics serve as confirmation and as an estimate:
$M-\Mp\in[C_n,\ M-\Mp_n]$ with $M\approx M_n$ by Theorem~\ref{thm:conv}(a), and
rigorously $\Mp\in[\Mp_n,B_n]$.
\end{remark}

\subsection{Nystr\"om check of the Fredholm equation}\label{sec:nystrom}
Discretize $2\rho+K\rho=0$ with the $8n$ nodes of Lemma~\ref{lem:orbit} and
midpoint weights $\omega_k=\ell((k-\frac12)h)\,h$. By
Theorem~\ref{thm:exist}(v), $\rho$ is $G$-invariant. Since arclength is
$G$-invariant and $K(s,t)$ depends on $t$ only through $\gamma(t)$,
\[
\int K(s,t)\rho(t)\,dt=\sum_{g\in G}\int_{\text{fund}}K(s,g\cdot t)\rho(t)\,dt .
\]
This gives the $n\times n$ system $A_n\rho=0$ with
$A_n=2I+\widehat K_n\,\mathrm{diag}(\omega)$ and
$(\widehat K_n)_{ij}=\sum_gK(x_i,gx_j)$, where the diagonal term $g=e$, $j=i$ is
$0$ by Lemma~\ref{lem:diag}. The kernel is continuous and the midpoint rule is a
convergent Riemann sum. By collectively compact operator approximation theory
\cite[Ch.~10--12]{Kr}, one expects exactly one singular value of $A_n$ to tend
to $0$ and the corresponding singular vector to approximate $\rho$; this is
used only as a diagnostic. With the normalization $8\sum_j\rho_j\omega_j=1$ we
report:
\begin{itemize}
\item the smallest and next-smallest singular values of $A_n$. Since $K$ is
compact, the singular values of $2I+K$ cluster at $2$, so a one-dimensional
kernel shows up as one singular value near $0$ and the next one near $2$;
\item $M_{\mathrm{Nys}}$, the mean of the potential of $\rho\,ds$ at the nodes,
and the potential spread (max minus min), which should be small;
\item $\rho$ at the axis point $(1,0)$, computed from
$\rho(s_0)=-\frac12\int K(s_0,t)\rho(t)\,dt$;
\item the range of $\varphi$ where $\rho<0$.
\end{itemize}

\section{Results for \texorpdfstring{$x^4+y^4=1$}{x\textasciicircum 4+y\textasciicircum 4=1}}\label{sec:expected}

\begin{center}
\begin{tabular}{@{}lll@{}}
\toprule
Quantity & $x^2+y^2=1$ & $x^4+y^4=1$ (observed) \\
\midrule
$M_n$, $\Mp_n$ & both $\to4/\pi\approx1.27324$ & $M_n>\Mp_n$, gap $\to0.0042338$ \\
$C_n$ & $\le0$ necessarily (since $M=\Mp$) & $>0$ for every $n$ tested \\
negative signed weights & none (uniform weights) & on $0\le\varphi<\varphi^*\approx0.35995$ \\
support of $v^+$ & all nodes & $\varphi\ge\varphi_b\approx0.57718$ only \\
$\rho$ at $(1,0)$ & $1/(2\pi)\approx0.159155$ & $\approx-0.110091$ \\
smallest, next-smallest SVs of $A_n$ & one $\to0$, next $\approx2$ & $9.3\times10^{-8}$ and $2.0$ ($n=1000$) \\
\bottomrule
\end{tabular}
\end{center}

\noindent For the circle the nodes are equally spaced (Lemma~\ref{lem:orbit}),
so the distance matrix is circulant and uniform weights give an exactly constant
potential.

\medskip
\emph{Sanity check (circle, $q=2$, $n=200$).} The run returned
$M_n=\Mp_n=1.27324=4/\pi$ to the digits shown, with no negative signed weights.

\medskip
All runs use refinement $R=16$. The values below are the machine-precision
results reloaded from the saved files and shown to $12$ significant digits.
(Trailing zeros dropped by \texttt{NumberForm} have been restored.) The row
$n=750$ comes from the parallel run; for $n=250,500,1000$ the parallel and
serial runs agree exactly.

\begin{table}[h]
	\centering\footnotesize
	\caption{Discrete signed and positive energies for $x^4+y^4=1$.}
	\label{tab:fermat4E}
	\begin{tabular}{@{}rrccc@{}}
		\toprule
		$n$ & $m=8n$ & $M_n$ & $\Mp_n$ & $M_n-\Mp_n$\\
		\midrule
		250 &  2000 & 1.45694033009 & 1.45270666672 & 0.00423366336730\\
		500 &  4000 & 1.45694133491 & 1.45270760157 & 0.00423373333836\\
		750 &  6000 & 1.45694152099 & 1.45270777450 & 0.00423374649027\\
		1000 &  8000 & 1.45694158612 & 1.45270783497 & 0.00423375114552\\
		2000 & 16000 & 1.45694164892 & 1.45270789335 & 0.00423375557241\\
		\bottomrule
	\end{tabular}
\end{table}

\begin{table}[h]
	\centering\footnotesize
	\caption{Upper bound $B_n$, certificate $C_n$, and solver diagnostics. Note that
		$M_n-\Mp_n-C_n=B_n-\Mp_n$.}
	\label{tab:fermat4C}
	\begin{tabular}{@{}rccccc@{}}
		\toprule
		$n$ & $B_n$ & $C_n$ & $n\,(B_n-\Mp_n)$ & status & KKT violation\\
		\midrule
		250 & 1.45294995831 & 0.00399037178382 & 0.0608228958688 & optimal & $-2.2\times10^{-16}$\\
		500 & 1.45282810344 & 0.00411323147291 & 0.0602509327237 & optimal & $\phantom{-}2.2\times10^{-16}$\\
		750 & 1.45278785487 & 0.00415366612117 & 0.0600602768284 & optimal & $0$\\
		1000 & 1.45276779992 & 0.00417378619680 & 0.0599649487159 & optimal & $\phantom{-}6.7\times10^{-16}$\\
		2000 & 1.45273780433 & 0.00420384459416 & 0.0598219564933 & optimal & $\phantom{-}6.7\times10^{-16}$\\
		\bottomrule
	\end{tabular}
\end{table}

\begin{table}[h]
	\centering\footnotesize
	\caption{Sign and support structure on the fundamental arc
		$0\le\varphi\le\pi/4$. $\varphi^*$ is the zero of the discrete signed density,
		found by linear interpolation between the last negative and first positive
		node. $\rho(\varphi_1)$ is the discrete signed density at the first node,
		$\varphi_1=\pi/(8n)$. $\varphi_b$ is the left edge of $\supp v^+$, estimated
		by treating the partial weight of the first support node as a partly filled
		cell.}
	\label{tab:fermat4S}
	\begin{tabular}{@{}rcccccc@{}}
		\toprule
		$n$ & \#\,neg.\ signed & $\varphi^*$ & $\rho(\varphi_1)$ & $\supp v^+$ & \#\,supp & $\varphi_b$\\
		\midrule
		250 & 115 & 0.359947746868 & $-0.110088513441$ & 184--250   &  67 & 0.577187857506\\
		500 & 229 & 0.359951691042 & $-0.110090278868$ & 368--500   & 133 & 0.577185029914\\
		750 & 344 & 0.359953249621 & $-0.110090605790$ & 552--750   & 199 & 0.577183750474\\
		1000 & 458 & 0.359953724493 & $-0.110090720226$ & 735--1000  & 266 & 0.577178070105\\
		2000 & 917 & 0.359954142550 & $-0.110090830612$ & 1470--2000 & 531 & 0.577178080115\\
		\bottomrule
	\end{tabular}
\end{table}

\emph{Nystr\"om check ($n=1000$).} The smallest singular value of $A_n$ is 
$9.30151083757\times10^{-8}$, and the
next-smallest is $2.0$, so the kernel is numerically
one-dimensional, as Theorem~\ref{thm:exist}(i) predicts. The potential of the
Nystr\"om density has mean $M_{\mathrm{Nys}}=1.45694164524$ and spread
$9.80\times10^{-8}$ over the nodes. The density at the flat point is
$\rho(1,0)=-0.11009086869$. The negative range is
$[0.000392699081699,\ 0.359319659754]$, which is node-for-node the same as the
discrete range at $n=1000$.

\begin{remark}[Maximal speed for $q=4$]\label{rem:speed}
	For $x^4+y^4=1$ in the polar parametrization,
	\[
	\ell_{\max}=\max_\varphi\sqrt{r^2+r'^2}=9\cdot5^{-5/4}\approx1.2037326,
	\]
	attained where $\cos2\varphi=\tfrac13$, i.e.,\
	$\varphi=\tfrac12\arccos\tfrac13\approx0.61548$, and at its images under $D_4$.
\end{remark}

\begin{proof}
	Put $S=\cos^4\varphi+\sin^4\varphi$, so that $r=S^{-1/4}$. Let
	$u=\sin^22\varphi\in[0,1]$.

	\emph{Step 1.} From $(\cos^2+\sin^2)^2=1$ we get
	$S=1-2\cos^2\varphi\sin^2\varphi=1-u/2$.

	\emph{Step 2.} Differentiating,
	$S'=-4\cos\varphi\sin\varphi(\cos^2\varphi-\sin^2\varphi)
	=-2\sin2\varphi\cos2\varphi=-\sin4\varphi$. Hence
	$r'=-\tfrac14S^{-5/4}S'=\tfrac14\sin4\varphi\,S^{-5/4}$.

	\emph{Step 3.} Using $\sin^24\varphi=4\sin^22\varphi\cos^22\varphi=4u(1-u)$,
	\[
	\ell^2=S^{-1/2}+\tfrac1{16}\sin^24\varphi\,S^{-5/2}
	=S^{-5/2}\Big(S^2+\tfrac{u(1-u)}4\Big).
	\]
	Expanding, $S^2+\tfrac{u(1-u)}{4}=1-u+\tfrac{u^2}4+\tfrac u4-\tfrac{u^2}4=1-\tfrac34u$,
	so $\ell^2=g(u):=(1-\tfrac34u)(1-\tfrac u2)^{-5/2}$.

	\emph{Step 4.} The logarithmic derivative is
	$\dfrac{g'}{g}=-\dfrac{3/4}{1-3u/4}+\dfrac{5/4}{1-u/2}$. It vanishes iff
	$5(1-\tfrac34u)=3(1-\tfrac u2)$, i.e.,\ $u=\tfrac89$. It is positive at $u=0$
	(value $\tfrac12$) and negative at $u=1$ (value $-\tfrac12$), so $u=\tfrac89$
	is the unique maximum on $[0,1]$.

	\emph{Step 5.} Therefore
	$g(\tfrac89)=\tfrac13(\tfrac59)^{-5/2}=\tfrac13\cdot\dfrac{243}{25\sqrt5}
	=\dfrac{81}{25\sqrt5}$, and so $\ell_{\max}=\dfrac{9}{5\cdot5^{1/4}}$.
	Finally, $u=\tfrac89$ with $0\le\varphi\le\pi/4$ means
	$\sin2\varphi=\tfrac{2\sqrt2}3$, i.e.,\ $\cos2\varphi=\tfrac13$.
\end{proof}

\begin{table}[h]
	\centering\footnotesize
	\caption{Extrapolated continuum values. For a quantity with error $c/n^2$,
		the extrapolation from $n$ and $2n$ is $(4x_{2n}-x_n)/3$; we report the
		$1000/2000$ value and, in parentheses, the $500/1000$ value. The estimate of
		$M-\Mp$ from $C_n$ uses two stages: $2C_{2n}-C_n$ (to remove $a/n$), then
		$(4y_{2n}-y_n)/3$.}
	\label{tab:fermat4X}
	\begin{tabular}{@{}lll@{}}
		\toprule
		Quantity & Estimate & Method\\
		\midrule
		$M$            & $1.45694166985$ \ $(1.45694166985)$ & $n^{-2}$ extrapolation of $M_n$ (all three pairs agree)\\
		$\Mp$          & $1.45270791281$ \ $(1.45270791277)$ & $n^{-2}$ extrapolation of $\Mp_n$\\
		$M-\Mp$        & $0.00423375705$ \ $(0.00423375708)$ & $n^{-2}$ extrapolation of $M_n-\Mp_n$\\
		$M-\Mp$        & $0.00423375702$ \ $(0.00423375751)$ & two-stage extrapolation of $C_n$\\
		$\rho(1,0)$    & $-0.110090867408$ \ $(-0.110090867346)$ & $n^{-2}$ extrapolation of $\rho(\varphi_1)$\\
		$\rho(1,0)$    & $-0.11009086869$ & Nystr\"om, $n=1000$\\
		$\varphi^*$    & $0.359954$ & finest runs (rate irregular)\\
		$\varphi_b$    & $0.57718$  & finest runs (first-order estimator)\\
		$\ell_{\max}$  & $9\cdot5^{-5/4}=1.2037326$ & Remark~\ref{rem:speed} (exact)\\
		\bottomrule
	\end{tabular}
\end{table}

\emph{Observations.}
\begin{enumerate}[label=(\roman*)]
	\item \emph{Certificate.} $C_n>0$ for every $n$ tested. By
	Theorem~\ref{thm:cert}, and modulo floating-point rounding, this confirms
	$\Mp<M$ (Corollary~\ref{cor:fermat}). From the $n=2000$ run, rounded outward
	in the eleventh significant digit:
	\[
	1.4527078933\le\Mp\le1.4527378044,\qquad M\ge1.4569416489,\qquad
	M-\Mp\ge0.0042038445 .
	\]

	\item \emph{Rate $n^{-2}$.} Under doubling of $n$, the successive differences
	of $M_n$ are $1.00482\times10^{-6}$, $2.5121\times10^{-7}$ and
	$6.280\times10^{-8}$; those of $\Mp_n$ are $9.3485\times10^{-7}$,
	$2.3340\times10^{-7}$ and $5.838\times10^{-8}$. Every ratio is $4.00\pm0.01$,
	and the same holds for $\rho(\varphi_1)$. For $M_n-\Mp_n$ the ratios are
	$3.93$ and $4.02$: the $n^{-2}$ coefficients of $M_n$ and $\Mp_n$
	($\approx0.0837$ and $\approx0.0778$) nearly cancel, leaving a small
	coefficient $\approx0.0059$, so higher-order terms are relatively more
	visible. For this reason the $250/500$ extrapolations of $\Mp$ and $M-\Mp$
	are less accurate (off by $\approx4\times10^{-10}$), and we report only the
	$500/1000$ and $1000/2000$ values. The $n^{-2}$ rate is observed, not proved
	(Remark~\ref{rem:rates}). Both $M_n$ and $\Mp_n$ increase with $n$,
	consistent with \eqref{eq:monotone}. The $n=750$ values lie on the fitted
	$c/n^2$ curves to within $10^{-10}$. The extrapolations
	(Table~\ref{tab:fermat4X}) give
	\[
	M\approx1.4569416699,\qquad \Mp\approx1.4527079128,\qquad
	M-\Mp\approx0.0042337570,
	\]
	with uncertainty a few units in the last digit, judged by the agreement of
	the $500/1000$ and $1000/2000$ extrapolations and of the two routes to
	$M-\Mp$.

	\item \emph{Where the certificate loses.} By construction,
	$B_n-\Mp_n=\delta_n+2\big(\max_kU_{\mu^+_n}(\beta(\vartheta_k))-\Mp_n\big)$ with
	$\delta_n=1.01\,\ell_{\max}\pi/(4Rn)$. Fitting Table~\ref{tab:fermat4C} with
	$n(B_n-\Mp_n)=a+b/n$ gives $a=0.05967896$ and $b=0.28598$, the same from the
	$500/1000$ and $1000/2000$ pairs. Remark~\ref{rem:speed} gives
	$1.01\,\ell_{\max}\pi/(4R)=0.05967897$. So the loss is almost entirely the
	Lipschitz grid term, and the discrete potential exceeds $\Mp_n$ between nodes
	by only about $0.143/n^2$. Consequently
	$C_n=(M-\Mp)-a/n-O(n^{-2})$. The one-stage Richardson value
	$2C_{2000}-C_{1000}=0.00423390299$ overshoots by about $1.5\times10^{-7}$,
	which is the leftover $n^{-2}$ term. The two-stage value $0.00423375702$
	agrees with direct extrapolation of $M_n-\Mp_n$ to $3\times10^{-11}$. Taking
	$R=64$ would cut the loss $a/n$ by a factor of four. (The sharper
	interpolation bound of Proposition~\ref{prop:enclose} could replace the
	Lipschitz term, but it requires $\kappa\le\kappa_{\max}$ with the
	rolling-disk property, which is fine here, and an even $R$.)

	\item \emph{Negative arc of the signed equilibrium.} The signed density is
	negative exactly on $0\le\varphi<\varphi^*$, with $\varphi^*\approx0.359954$
	(about $20.624^\circ$, the point $\approx(0.99505,\,0.37449)$). By $D_4$
	symmetry this gives an arc around each axis point. The minimum is at the flat
	point: extrapolating $\rho(\varphi_1)$ (which is even in $\varphi$, so its
	error is $O(n^{-2})$) gives $-0.11009086734$ from the $250/500$ and
	$500/1000$ pairs, which agree to $3\times10^{-12}$, and $-0.11009086741$ from
	the $1000/2000$ pair. The $6\times10^{-11}$ discrepancy is most likely
	rounding error in the $n=2000$ solve, so we quote $\rho(1,0)=-0.110090867$.
	This agrees with the independent Nystr\"om value $-0.11009086869$ to
	$1.3\times10^{-9}$. The maximum of the signed density is on the diagonal, 
	$\rho\approx0.6463$. The estimates of $\varphi^*$ do not converge at a clean
	rate, but the two finest runs differ by only $4.2\times10^{-7}$; we quote six
	digits. This supports the first half of Conjecture~\ref{conj:sign}.

	\item \emph{Support of the positive optimum.} $\supp\mu_0$ begins at
	$\varphi_b\approx0.57718$ (about $33.070^\circ$, the point
	$\approx(0.95951,\,0.62478)$). The five estimates lie in
	$[0.577178,\,0.577188]$. The edge-cell estimator is only first order in $h$,
	and depends on where the edge falls relative to the grid, so we quote five
	digits. The support fractions $\#\supp/n=0.268,\,0.266,\,0.2653,\,0.266,\,0.2655$
	are consistent with $(\pi/4-\varphi_b)/(\pi/4)\approx0.2651$. The positive
	density jumps from $0$ to about $0.28$ at the edge and rises to about
	$0.6557$ on the diagonal. The excluded arc around each axis point has
	half-width $\varphi_b\approx0.5772$, well beyond $\varphi^*$. So $\mu_0$ also
	avoids the arc $\varphi^*<\varphi<\varphi_b$, where the signed density is
	already positive. This supports the second half of Conjecture~\ref{conj:sign},
	and is consistent with Corollary~\ref{cor:support}.
\end{enumerate}

\section{Results for \texorpdfstring{$x^6+y^6=1$}{x\textasciicircum 6+y\textasciicircum 6=1}}\label{sec:fermat6}

Corollary~\ref{cor:fermat} proves $\Mp(F_6)<M(F_6)$. We ran the same
computations as in Section~\ref{sec:expected}, with \texttt{setCurve[3]} in
Appendix~\ref{app:code}, refinement $R=16$, and $n=250,500,1000,2000$; the 
row $n=750$ comes from the parallel run, which also re-saved $n=250,500,1000$. 
The parallel and serial energies agree in every
digit shown, and the nodal densities differ by at most $6\times10^{-11}$. The
tables were rebuilt by the reload-and-tabulate cell at $12$ significant digits, 
with trailing zeros restored. The circle sanity check is the same as in
Section~\ref{sec:expected}.

\begin{table}[h]
	\centering\footnotesize
	\caption{Discrete signed and positive energies for $x^6+y^6=1$.}
	\label{tab:fermat6E}
	\begin{tabular}{@{}rrccc@{}}
		\toprule
		$n$ & $m=8n$ & $M_n$ & $\Mp_n$ & $M_n-\Mp_n$\\
		\midrule
		250 &  2000 & 1.54190933387 & 1.53094740782 & 0.0109619260476\\
		500 &  4000 & 1.54191131655 & 1.53094925174 & 0.0109620648120\\
		750 &  6000 & 1.54191168372 & 1.53094959195 & 0.0109620917674\\
		1000 &  8000 & 1.54191181223 & 1.53094971101 & 0.0109621012227\\
		2000 & 16000 & 1.54191193615 & 1.53094982603 & 0.0109621101155\\
		\bottomrule
	\end{tabular}
\end{table}

\begin{table}[h]
	\centering\footnotesize
	\caption{Upper bound $B_n$, certificate $C_n$, and solver diagnostics for
		$x^6+y^6=1$. As before, $M_n-\Mp_n-C_n=B_n-\Mp_n$.}
	\label{tab:fermat6C}
	\begin{tabular}{@{}rccccc@{}}
		\toprule
		$n$ & $B_n$ & $C_n$ & $n\,(B_n-\Mp_n)$ & status & KKT violation\\
		\midrule
		250 & 1.53121951429 & 0.0106898195741 & 0.0680266183731 & optimal & $2.2\times10^{-16}$\\
		500 & 1.53108313220 & 0.0108281843583 & 0.0669402268184 & optimal & $0$\\
		750 & 1.53103836274 & 0.0108733209813 & 0.0665780895808 & optimal & $6.7\times10^{-16}$\\
		1000 & 1.53101610803 & 0.0108957042018 & 0.0663970209427 & optimal & $0$\\
		2000 & 1.53098288874 & 0.0109290474070 & 0.0661254169367 & optimal & $4.4\times10^{-16}$\\
		\bottomrule
	\end{tabular}
\end{table}

\begin{table}[h]
	\centering\footnotesize
	\caption{Sign and support structure for $x^6+y^6=1$ on the fundamental arc
		$0\le\varphi\le\pi/4$. The columns are as in Table~\ref{tab:fermat4S}.}
	\label{tab:fermat6S}
	\begin{tabular}{@{}rcccccc@{}}
		\toprule
		$n$ & \#\,neg.\ signed & $\varphi^*$ & $\rho(\varphi_1)$ & $\supp v^+$ & \#\,supp & $\varphi_b$\\
		\midrule
        250 & 157 & 0.491905871902 & $-0.0929100902047$ & 215--250   &  36 & 0.674457509028\\
        500 & 313 & 0.491913651345 & $-0.0929093628289$ & 430--500   &  71 & 0.674451173519\\
        750 & 470 & 0.491916672005 & $-0.0929092281357$ & 645--750   & 106 & 0.674448599748\\
        1000 & 626 & 0.491917703138 & $-0.0929091810506$ & 859--1000  & 142 & 0.674438611308\\
        2000 & 1253 & 0.491918468996 & $-0.0929091346886$ & 1718--2000 & 283 & 0.674438282195\\
		\bottomrule
	\end{tabular}
\end{table}

\emph{Nystr\"om check ($n=1000$).} The smallest singular value of $A_n$ is 
$2.01445698421\times10^{-7}$, and the
next-smallest is $2.0$. The Nystr\"om density has
potential mean $M_{\mathrm{Nys}}=1.54191193635$ and spread
$1.65\times10^{-7}$ over the nodes. At the flat point,
$\rho(1,0)=-0.0929091256119$. The negative range is
$[0.000392699081699,\ 0.491266551205]$, node for node the same as the discrete
range at $n=1000$.

\begin{remark}[Maximal speed for $q=6$]\label{rem:speed6}
	For $x^6+y^6=1$ in the polar parametrization,
	\[
	\ell_{\max}=(4-\sqrt{15})^{1/2}\Big(\frac{3\sqrt{15}-10}{5}\Big)^{-7/6}
	\approx1.3282800,
	\]
	attained where $\sin^22\varphi=4-\tfrac45\sqrt{15}$, i.e.,\
	$\varphi\approx0.62587$, and at its images under $D_4$.
\end{remark}

\begin{proof}
	Put $S=\cos^6\varphi+\sin^6\varphi$, so that $r=S^{-1/6}$. Let
	$u=\sin^22\varphi\in[0,1]$.
	
	\emph{Step 1.} Since $(c^2+s^2)^3=1$,
	$S=1-3\cos^2\varphi\sin^2\varphi=1-\tfrac34u$.
	
	\emph{Step 2.} Differentiating, $S'=-\tfrac34\cdot4\sin2\varphi\cos2\varphi
	=-\tfrac32\sin4\varphi$. Hence $r'=-\tfrac16S^{-7/6}S'=\tfrac14\sin4\varphi\,S^{-7/6}$.
	
	\emph{Step 3.} Using $\sin^24\varphi=4u(1-u)$,
	\[
	\ell^2=S^{-1/3}+\tfrac1{16}\sin^24\varphi\,S^{-7/3}
	=S^{-7/3}\Big(S^2+\tfrac{u(1-u)}4\Big)=S^{-7/3}h(u),\qquad
	h(u)=1-\tfrac54u+\tfrac5{16}u^2 .
	\]
	Here $h$ is decreasing on $[0,1]$, since its vertex is at $u=2$, and
	$h(1)=\tfrac1{16}>0$.
	
	\emph{Step 4.} Put $g=\ell^2$. Then
	$g'/g=h'/h+\tfrac{7/4}{S}$, and
	\[
	hS\cdot\frac{g'}{g}=\big(-\tfrac54+\tfrac58u\big)\big(1-\tfrac34u\big)
	+\tfrac74h(u)=\frac{32-40u+5u^2}{64}.
	\]
	This is positive at $u=0$ and equal to $-\tfrac3{64}$ at $u=1$. Its only root in
	$[0,1]$ is $u^*=4-\tfrac45\sqrt{15}\approx0.901613$, which is therefore the
	unique maximum.
	
	\emph{Step 5.} At $u^*$, $5u^{*2}=40u^*-32$, so
	$h(u^*)=\tfrac54u^*-1=4-\sqrt{15}$ and
	$S(u^*)=1-\tfrac34u^*=(3\sqrt{15}-10)/5$. Hence
	$\ell_{\max}^2=(4-\sqrt{15})\big((3\sqrt{15}-10)/5\big)^{-7/3}$.
\end{proof}

\begin{table}[h]
	\centering\footnotesize
	\caption{Extrapolated continuum values for $x^6+y^6=1$. The conventions are
		as in Table~\ref{tab:fermat4X}: we report the $1000/2000$ value and, in
		parentheses, the $500/1000$ value.}
	\label{tab:fermat6X}
	\begin{tabular}{@{}lll@{}}
		\toprule
		Quantity & Estimate & Method\\
		\midrule
		$M$            & $1.54191197746$ \ $(1.54191197746)$ & $n^{-2}$ extrapolation of $M_n$ (all three pairs agree to $10^{-11}$)\\
		$\Mp$          & $1.53094986438$ \ $(1.53094986410)$ & $n^{-2}$ extrapolation of $\Mp_n$\\
		$M-\Mp$        & $0.0109621130798$ \ $(0.0109621133596)$ & $n^{-2}$ extrapolation of $M_n-\Mp_n$\\
		$M-\Mp$        & $0.0109621128013$ \ $(0.0109621156794)$ & two-stage extrapolation of $C_n$\\
		$\rho(1,0)$    & $-0.0929091192346$ \ $(-0.0929091204578)$ & $n^{-2}$ extrapolation of $\rho(\varphi_1)$\\
		$\rho(1,0)$    & $-0.0929091256119$ & Nystr\"om, $n=1000$\\
		$\varphi^*$    & $0.49192$ & finest runs (rate irregular)\\
		$\varphi_b$    & $0.67444$ & finest runs (first-order estimator)\\
		$\ell_{\max}$  & $1.3282800$ & Remark~\ref{rem:speed6} (exact)\\
		\bottomrule
	\end{tabular}
\end{table}

\emph{Observations.}
\begin{enumerate}[label=(\roman*)]
	\item \emph{Certificate.} $C_n>0$ for every $n$ tested. Modulo
	floating-point rounding, this confirms $\Mp<M$
	(Corollary~\ref{cor:fermat}). From the $n=2000$ run, rounded outward:
	\[
	1.5309498260\le\Mp\le1.5309828888,\qquad M\ge1.5419119361,\qquad
	M-\Mp\ge0.0109290474 .
	\]
	
	\item \emph{Rate $n^{-2}$.} Under doubling of $n$:
	\begin{itemize}
		\item The successive differences of $M_n$ are $1.98268\times10^{-6}$,
		$4.9568\times10^{-7}$ and $1.2392\times10^{-7}$, with both ratios $4.000$.
		\item Those of $\Mp_n$ have ratios $4.015$ and $3.993$.
		\item Those of $M_n-\Mp_n$ have ratios $3.81$ and $4.09$. As for $q=4$, the
		$n^{-2}$ coefficients of $M_n$ and $\Mp_n$ ($\approx0.1652$ and
		$\approx0.1534$) nearly cancel, leaving $\approx0.0118$. So higher-order terms
		are relatively more visible, and the $250/500$ extrapolations of $\Mp$ and
		$M-\Mp$ are off by about $2\times10^{-9}$. We report only the $500/1000$ and
		$1000/2000$ values.
	\end{itemize}
	The rate is observed, not proved (Remark~\ref{rem:rates}). The extrapolations
	give
	\[
	M\approx1.5419119775,\qquad \Mp\approx1.5309498644,\qquad
	M-\Mp\approx0.010962113 .
	\]
	The difference of the first two equals the direct estimate
	$0.0109621131$. The two routes to $M-\Mp$ agree to $3\times10^{-10}$.
	
	\item \emph{Where the certificate loses.} Fitting Table~\ref{tab:fermat6C}
	with $n(B_n-\Mp_n)=a+b/n$ gives $a=0.06585381$ and $b=0.5432$, the same from
	the $500/1000$ and $1000/2000$ pairs. Remark~\ref{rem:speed6} gives
	$1.01\,\ell_{\max}\pi/(4R)=0.06585381$. So, as for $q=4$, the loss is almost
	entirely the Lipschitz grid term, and the discrete potential exceeds $\Mp_n$
	between nodes by only about $0.272/n^2$. The one-stage value
	$2C_{2000}-C_{1000}=0.0109623906$ overshoots by $2.8\times10^{-7}$, which is
	$b/(2n^2)$ at $n=1000$. The two-stage value removes this.
	
	\item \emph{Negative arc of the signed equilibrium.} The signed density is
	negative exactly on $0\le\varphi<\varphi^*$, with $\varphi^*\approx0.49192$
	(about $28.185^\circ$, the point $\approx(0.99611,\,0.53377)$). The fractions
	$\#\mathrm{neg}/n=0.628,\,0.626,\,0.6267,\,0.626,\,0.6265$ are consistent with
	$\varphi^*/(\pi/4)\approx0.6263$. The estimates of $\varphi^*$ converge
	irregularly; successive differences are $7.8\times10^{-6}$,
	$4.1\times10^{-6}$ and $7.7\times10^{-7}$. So we quote five digits.
	
	The minimum is at the flat point. The $250/500$ and $500/1000$ extrapolations
	of $\rho(\varphi_1)$ agree to $9\times10^{-11}$ and give
	$\rho(1,0)=-0.092909120$. The $1000/2000$ value differs by
	$1.2\times10^{-9}$, and the second ratio of differences of $\rho(\varphi_1)$
	is $3.92$ instead of $4.00$. Both are consistent with rounding error in the
	$n=2000$ solve, as for $q=4$. The independent Nystr\"om value agrees to
	$5\times10^{-9}$. The maximum of the signed density is on the diagonal, 
	$\rho\approx1.0690$ (for $q=4$: $\approx0.6463$). This supports the first 
	half of Conjecture~\ref{conj:sign} for $q=6$.
	
	\item \emph{Support of the positive optimum.} $\supp\mu_0$ begins at
	$\varphi_b\approx0.67444$ (about $38.643^\circ$, the point
	$\approx(0.96207,\,0.76918)$). The five estimates lie in
	$[0.674438,\,0.674458]$, and the two finest differ by $3.3\times10^{-7}$. 
	The support fractions $\#\supp/n=0.144,\,0.142,\,0.1413,\,0.142,\,0.1415$ 
	are consistent with $(\pi/4-\varphi_b)/(\pi/4)\approx0.1413$. The positive 
	density jumps from $0$ to about $0.5446$ at the edge and rises to
	about $1.1095$ on the diagonal; it exceeds the signed density there
	($1.0690$), because the same unit mass is spread over a much shorter arc. 
	The excluded arc around each
	axis point has half-width $\varphi_b\approx0.6744$, well beyond
	$\varphi^*$. This supports the second half of Conjecture~\ref{conj:sign},
	and is consistent with Corollary~\ref{cor:support}.
	
	\item \emph{Comparison with $q=4$.} Going from $q=4$ to $q=6$:
	\begin{itemize}
		\item the gap $M-\Mp$ grows by a factor of $2.59$, from $0.0042338$ to
		$0.0109621$;
		\item the negative arc widens from $\varphi^*\approx0.35995$ to $0.49192$;
		\item the excluded arc widens from $\varphi_b\approx0.57718$ to $0.67444$, so
		the support fraction shrinks from $0.265$ to $0.141$;
		\item the minimum density becomes less negative, from $-0.1101$ to $-0.0929$.
		\item the positive density on the diagonal rises from $\approx0.6557$ to
		$\approx1.1095$, and its jump at the support edge from $\approx0.28$ to
		$\approx0.54$.
	\end{itemize}
	This fits the axis region being flatter for larger $q$:
	Proposition~\ref{prop:fermat}(c) gives $\kappa\sim(q-1)|y|^{q-2}$ near
	$(1,0)$.
\end{enumerate}

\section{Rendezvous numbers and rigorous enclosures}\label{sec:rendezvous}

\begin{theorem}[Gross \cite{Gr}]\label{thm:gross}
Let $(A,d)$ be a compact connected metric space. There is a unique number
$r(A)$, the \emph{rendezvous number}, such that for every finite list
$x_1,\dots,x_n\in A$ (repetitions allowed) there is $y\in A$ with
$\frac1n\sum_{i=1}^nd(x_i,y)=r(A)$.
\end{theorem}

\begin{proposition}[Potentials bracket $r$]\label{prop:rend}
Let $A\subset\R^d$ be compact and connected. For every $\mu\in\Pm(A)$,
\[
\min_AU_\mu\ \le\ r(A)\ \le\ \max_AU_\mu .
\]
Consequently $r(A)\le\Mp(A)$, and if $\Mp(A)=M(A)$ then $r(A)=\Mp(A)=M(A)$.
\end{proposition}

\begin{proof}
\emph{Step 1 (equal-weight approximation).} Since $A$ is a compact metric
space, the measures $\frac1n\sum_{i\le n}\delta_{x_i}$ (repetitions allowed)
are weak-$*$ dense in $\Pm(A)$. Indeed, finitely supported measures are dense,
and their weights can be approximated by rationals with a common denominator.
Choose such $\mu_k\to\mu$.

\emph{Step 2 (uniform convergence of potentials).} $U_{\mu_k}\to U_\mu$
pointwise, because $|x-\cdot|$ is continuous. All $U_{\mu_k}$ are
$1$-Lipschitz (Lemma~\ref{lem:lip}), so on the compact set $A$ the convergence
is uniform.

\emph{Step 3.} By Theorem~\ref{thm:gross}, for each $k$ there is $y_k\in A$
with $U_{\mu_k}(y_k)=r(A)$. Hence $\min_AU_{\mu_k}\le r(A)\le\max_AU_{\mu_k}$.
Let $k\to\infty$ using Step 2.

\emph{Step 4.} For $\mu=\mu_0$, $\max_AU_{\mu_0}=\Mp$
(Proposition~\ref{prop:bjorck}), so $r\le\Mp$. If $\Mp=M$, then $U_{\mu_0}$ is
constant (Theorem~\ref{thm:criterion}) and equals $I(\mu_0)=\Mp$, so the two
bounds coincide.
\end{proof}

\begin{remark}
For the Fermat curves with $q>2$, Corollary~\ref{cor:fermat} gives
$r\le\Mp<M$. So on these curves the rendezvous number is \emph{not} the
signed maximum, whereas on curves with $\Mp=M$ it is.
\end{remark}

To turn Proposition~\ref{prop:rend} into a computation, we bound the potential
of a discrete measure between grid points. The Lipschitz bound of
Lemma~\ref{lem:grid} loses $O(1/n)$; curvature gives $O(1/n^2)$.

\begin{lemma}[Bounds on the kernel]\label{lem:Kbounds}
Let $A$ be a planar curve satisfying (C) that bounds a convex region, with
$0\le\kappa\le\kappa_{\max}$. Then
\[
-\kappa_{\max}\le K(s,t)\le\kappa_{\max}/2\qquad(s,t\in\Tor).
\]
\end{lemma}

\begin{proof}
If $\kappa_{\max}=0$ there is nothing to prove, since a closed curve cannot have
$\kappa\equiv0$. By Blaschke's rolling theorem \cite{Bl}, for each $s$ the
closed disk of radius $1/\kappa_{\max}$ that is tangent to $A$ at $\gamma(s)$
and lies on the side of $N(s)$ is contained in the closed convex region bounded
by $A$. So no point of $A$ lies in its interior:
$|\gamma(t)-\gamma(s)-N(s)/\kappa_{\max}|\ge1/\kappa_{\max}$. Squaring and
using $(\gamma(t)-\gamma(s))\cdot N(s)=f\sigma$ gives
$f^2-2f\sigma/\kappa_{\max}\ge0$, i.e.,\ $\sigma/f\le\kappa_{\max}/2$. Since
$0\le\sigma\le1$ (Section~\ref{sec:setting}),
$0\le\sigma^2/f\le\kappa_{\max}/2$ and $0\le\kappa\sigma\le\kappa_{\max}$.
Now use \eqref{eq:Kplanar}.
\end{proof}

\begin{proposition}[Grid enclosure]\label{prop:enclose}
Let $A$ be a $D_4$-invariant curve in polar form satisfying the hypotheses of
Lemma~\ref{lem:Kbounds}, with speed $\ell\le\ell_{\max}$. Let $X_n$ be as in
Lemma~\ref{lem:orbit}, let $\mu_n$ be a $D_4$-invariant probability measure
supported on $X_n$, let $R$ be even, and let $\vartheta_k=k\pi/(4Rn)$,
$k=0,\dots,Rn$. Put
\[
E=\frac{\kappa_{\max}}{8}\Big(\frac{\ell_{\max}\pi}{4Rn}\Big)^2,\qquad
U^{\min}=\min_kU_{\mu_n}(\beta(\vartheta_k)),\quad
U^{\max}=\max_kU_{\mu_n}(\beta(\vartheta_k)).
\]
Then $U^{\min}-E\le\min_AU_{\mu_n}\le\max_AU_{\mu_n}\le U^{\max}+E$. Hence
\[
U^{\min}-E\ \le\ r(A)\ \le\ U^{\max}+E,\qquad
I(\mu_n)\le\Mp(A)\le2(U^{\max}+E)-I(\mu_n),
\]
and $M(A)\ge M_n$.
\end{proposition}

\begin{proof}
\emph{Step 1 (no atom inside a grid cell).} The nodes have polar angles
$(j-\tfrac12)\pi/(4n)=(R(j-1)+R/2)\pi/(4Rn)$, which are grid angles because $R$
is even. Every point of $X_n$ has a polar angle of this form, and so do its
images under $D_4$ folded into $[0,\pi/4]$. So no atom of $\mu_n$ lies in the
interior of any grid arc $\beta([\vartheta_k,\vartheta_{k+1}])$.

\emph{Step 2 (second derivative).} On such an arc, in arclength,
$g(s)=U_{\mu_n}(\gamma(s))=\sum_jw_jf(s,t_j)$ is $C^2$ with
$g''=\sum_jw_jK(s,t_j)$ (Lemma~\ref{lem:deriv}). By Lemma~\ref{lem:Kbounds},
$|g''|\le\kappa_{\max}$, since the weights are nonnegative and sum to one.

\emph{Step 3 (interpolation).} If $|g''|\le k$ on $[a,b]$ and $L$ is the linear
interpolant of $g$ at $a,b$, then $|g-L|\le k(s-a)(b-s)/2\le k(b-a)^2/8$. The
arc has arclength $b-a\le\ell_{\max}\pi/(4Rn)$, and $L$ lies between the two
grid values. So on each arc, $U^{\min}-E\le g\le U^{\max}+E$.

\emph{Step 4.} By $D_4$-invariance, the arcs cover $A$. Apply
Proposition~\ref{prop:rend}, Proposition~\ref{prop:upper} and
\eqref{eq:monotone}.
\end{proof}

\begin{remark}[Width of the enclosure]\label{rem:width}
If the discrete signed equilibrium is positive, take $\mu_n$ to be it. Its
potential equals $M_n$ at every node, so $U^{\min}=M_n$ and the lower end of the
enclosure is $M_n-E$. Between atoms the potential bulges upward. The atoms
create kinks, and in between $g''\approx-2\rho$ by
Proposition~\ref{prop:distr}. The bulge is about $\rho h_s^2/4$, where $h_s$ is
the arclength spacing of the nodes. So the width is about
$\max(\rho\,h_s^2)/4+2E=O(n^{-2})$.
\end{remark}

\section{Two curves with \texorpdfstring{$\Mp=M$}{M+ = M}}\label{sec:twocurves}

\subsection{The curves and exact constants}
We study
\[
Q:\ x^4+x^2y^2+y^4=1,\qquad
S:\ x^6+2x^4y^2+2x^2y^4+y^6=(x^2+y^2)(x^4+x^2y^2+y^4)=1 .
\]
Put $u=\sin^22\varphi\in[0,1]$ and $\Sigma(\varphi)=1-\tfrac14u$. Since
$\cos^4\varphi+\cos^2\varphi\sin^2\varphi+\sin^4\varphi=1-\cos^2\varphi\sin^2\varphi=\Sigma$,
the polar forms are
\[
r_Q=\Sigma^{-1/4},\qquad r_S=\Sigma^{-1/6}.
\]
Both curves are real analytic and $D_4$-invariant.

\begin{lemma}\label{lem:polarS}
Let $r=\Sigma^{-\alpha}$ with $\alpha>0$. Then $\Sigma'=-\tfrac12\sin4\varphi$,
$\Sigma'^2=u(1-u)$, $\Sigma''=-2(1-2u)$, and
\[
\ell^2=\Sigma^{-2\alpha-2}\big(\Sigma^2+\alpha^2u(1-u)\big),\qquad
\kappa=\frac{\Sigma^{\alpha+1}\big[\Sigma^2+\alpha(\alpha-1)u(1-u)
-2\alpha\Sigma(1-2u)\big]}{\big(\Sigma^2+\alpha^2u(1-u)\big)^{3/2}} .
\]
\end{lemma}

\begin{proof}
$\Sigma=1-\tfrac14\sin^22\varphi$ gives $\Sigma'=-\tfrac12\sin2\varphi\cos2\varphi\cdot2
=-\tfrac12\sin4\varphi$. Then $\Sigma'^2=\tfrac14\sin^24\varphi=u(1-u)$, and
$\Sigma''=-2\cos4\varphi=-2(1-2u)$. Next,
$r'=-\alpha\Sigma^{-\alpha-1}\Sigma'$ and
$r''=\alpha(\alpha+1)\Sigma^{-\alpha-2}\Sigma'^2-\alpha\Sigma^{-\alpha-1}\Sigma''$.
Hence $r^2+r'^2=\Sigma^{-2\alpha-2}(\Sigma^2+\alpha^2\Sigma'^2)$ and
\[
r^2+2r'^2-rr''=\Sigma^{-2\alpha-2}\big[\Sigma^2+\alpha(\alpha-1)\Sigma'^2
+\alpha\Sigma\Sigma''\big].
\]
Insert these into \eqref{eq:polar}.
\end{proof}

\begin{proposition}[Exact constants]\label{prop:constants}
On the fundamental arc, $\ell$ and $\kappa$ are increasing functions of $u$.
Hence their extremes occur at the axis points ($u=0$) and the diagonals
($u=1$):
\begin{center}
\begin{tabular}{@{}lccc@{}}
\toprule
curve & $\ell_{\max}$ & $\kappa_{\min}$ & $\kappa_{\max}$\\
\midrule
$Q$ & $(4/3)^{1/4}\approx1.0745699$ & $1/2$ & $5/(\sqrt2\,3^{3/4})\approx1.5510081$\\
$S$ & $(4/3)^{1/6}\approx1.0491151$ & $2/3$ & $\tfrac{13}{9}(3/4)^{1/6}\approx1.3768218$\\
\bottomrule
\end{tabular}
\end{center}
In particular both curves are strictly convex.
\end{proposition}

\begin{proof}
\emph{$Q$ ($\alpha=\tfrac14$).} Lemma~\ref{lem:polarS} gives
$\ell^2=g(u)=(1-\tfrac{7}{16}u)\,\Sigma^{-5/2}$ and
\[
\kappa=\frac{\Sigma^{5/4}\big(\tfrac12+\tfrac{7}{16}u\big)}{(1-\tfrac7{16}u)^{3/2}} .
\]
For the speed, $g'/g=-\frac{7/16}{1-7u/16}+\frac{5/8}{1-u/4}$. This equals
$\tfrac3{16}$ at $u=0$, vanishes only at $u=\tfrac87>1$, and so is positive on
$[0,1]$. Hence $\ell_{\max}^2=g(1)=\tfrac9{16}(\tfrac34)^{-5/2}=2/\sqrt3$.
For the curvature,
\[
(\log\kappa)'=-\frac{5}{16\Sigma}+\frac{7/16}{\tfrac12+\tfrac7{16}u}
+\frac{21/32}{1-\tfrac7{16}u}\ \ge\ -\frac5{12}+0+\frac{21}{32}>0,
\]
using $\Sigma\ge\tfrac34$. So $\kappa_{\min}=\kappa(0)=\tfrac12$ and
$\kappa_{\max}=\kappa(1)=(\tfrac34)^{5/4}\cdot\tfrac{15}{16}\cdot\tfrac{64}{27}
=\tfrac{20}{9}(\tfrac34)^{5/4}=5/(\sqrt2\,3^{3/4})$.

\emph{$S$ ($\alpha=\tfrac16$).} Lemma~\ref{lem:polarS} gives
$\ell^2=h(u)\,\Sigma^{-7/3}$ with $h(u)=1-\tfrac{17}{36}u+\tfrac{5}{144}u^2$, and
\[
\kappa=\frac{\Sigma^{7/6}\big(\tfrac23+\tfrac u9+\tfrac{5u^2}{144}\big)}{h(u)^{3/2}} .
\]
For the speed, $1728\,\Sigma h\,(\log\ell^2)'=192-152u+5u^2$, whose roots are
$\approx1.32$ and $\approx29.1$. So it is positive on $[0,1]$, and
$\ell_{\max}^2=h(1)(\tfrac34)^{-7/3}=\tfrac9{16}(\tfrac43)^{7/3}=(\tfrac43)^{1/3}$.
For the curvature, write $N(u)=\tfrac23+\tfrac u9+\tfrac{5u^2}{144}$. Then
$(\log\kappa)'=-\tfrac{7}{24\Sigma}+N'/N-\tfrac32h'/h$. Here
$-\tfrac7{24\Sigma}\ge-\tfrac7{18}$ and $N'>0$. Also
$-h'=\tfrac{17}{36}-\tfrac{5u}{72}\ge\tfrac{29}{72}$ and $0<h\le1$, so
$-\tfrac32h'/h\ge\tfrac{29}{48}$. The sum is positive. So
$\kappa_{\min}=\kappa(0)=\tfrac23$ and
$\kappa_{\max}=(\tfrac34)^{7/6}\cdot\tfrac{13}{16}\cdot\tfrac{64}{27}
=\tfrac{13}{9}(\tfrac34)^{1/6}$.

In both cases $\kappa\ge\kappa_{\min}>0$, so the curve bounds a strictly convex
region \cite{dC}.
\end{proof}

The computed grid maxima of $\ell$ and $\kappa$, and the grid minimum of
$\kappa$, agree with these values to all twelve digits displayed
(\texttt{checkConstants} in Appendices~\ref{app:quartic} and~\ref{app:sextic}).
Lemma~\ref{lem:Kbounds} and Proposition~\ref{prop:enclose} therefore apply to
both curves.

\subsection{Discrete computations}
We use the scheme of Section~\ref{sec:numerics} with $R=8$. Since every
discrete signed weight turned out to be positive, the discrete positive
optimum equals the discrete signed one: the full support satisfies the KKT
conditions. The gap $M_n-\Mp_n$ was exactly $0$ at every $n$, and the nodal
potential was constant to within $3\times10^{-15}$.

\emph{Sanity check.} For the unit circle (the quartic code with $a=2$, or the
sextic code with $b=3$; $n=200$, so $8n=1600$ equally spaced points), the code
returned $M_n-4/\pi=-4.0906\times10^{-7}$. This is exactly
$\tfrac{2}{N}\cot\tfrac{\pi}{2N}-\tfrac4\pi=-\tfrac{\pi}{3N^2}+O(N^{-4})$ with
$N=1600$. The enclosure contained $4/\pi$, with width $6.74\times10^{-7}$.

\begin{table}[h]
\centering\footnotesize
\caption{Discrete results for $Q:\ x^4+x^2y^2+y^4=1$. $\rho_{\min}$ is at the
first node (next to the axis point) and $\rho(\varphi_n)$ at the last node
(next to the diagonal). The enclosures are from Proposition~\ref{prop:enclose}.}
\label{tab:Q}
\begin{tabular}{@{}rcccccc@{}}
\toprule
$n$ & $M_n$ & $\rho_{\min}$ & $\rho(\varphi_n)$ & $r_{\rm lo}$ & $r_{\rm hi}$ & $\Mp$ upper\\
\midrule
 250 & 1.33190015812 & 0.0108688801604 & 0.341623025318 & 1.33190012360 & 1.33190116599 & 1.33190217387\\
 500 & 1.33190049590 & 0.0108667168983 & 0.341630856953 & 1.33190048727 & 1.33190074787 & 1.33190099984\\
1000 & 1.33190058034 & 0.0108661761052 & 0.341632814951 & 1.33190057819 & 1.33190064334 & 1.33190070633\\
2000 & 1.33190060146 & 0.0108660408366 & 0.341633304430 & 1.33190060092 & 1.33190061720 & 1.33190063295\\
4000 & 1.33190060673 & 0.0108660077234 & 0.341633426429 & 1.33190060660 & 1.33190061067 & 1.33190061461\\
\bottomrule
\end{tabular}
\end{table}

\begin{table}[h]
\centering\footnotesize
\caption{Discrete results for $S:\ x^6+2x^4y^2+2x^2y^4+y^6=1$, as in
Table~\ref{tab:Q}.}
\label{tab:S}
\begin{tabular}{@{}rcccccc@{}}
\toprule
$n$ & $M_n$ & $\rho_{\min}$ & $\rho(\varphi_n)$ & $r_{\rm lo}$ & $r_{\rm hi}$ & $\Mp$ upper\\
\midrule
 250 & 1.30910244485 & 0.0588075395551 & 0.283878541703 & 1.30910241564 & 1.30910324501 & 1.30910404518\\
 500 & 1.30910270584 & 0.0588060860903 & 0.283883684243 & 1.30910269853 & 1.30910290588 & 1.30910310592\\
1000 & 1.30910277108 & 0.0588057227746 & 0.283884969966 & 1.30910276926 & 1.30910282109 & 1.30910287110\\
2000 & 1.30910278740 & 0.0588056319478 & 0.283885291388 & 1.30910278694 & 1.30910279990 & 1.30910281240\\
4000 & 1.30910279147 & 0.0588056080781 & 0.283885371581 & 1.30910279136 & 1.30910279460 & 1.30910279772\\
\bottomrule
\end{tabular}
\end{table}

\emph{Extrapolation.} For both curves, all four $n^{-2}$ Richardson values of
$M$ agree to twelve digits:
\[
M(Q)\approx1.33190060849,\qquad M(S)\approx1.30910279283 .
\]
The discrete error behaves like $M_n\approx M-c/n^2$, with $c=0.02815$ for $Q$
and $c=0.02175$ for $S$; the same constant is obtained at $n=250$ and $n=1000$.
For the densities:
\begin{itemize}
\item for $Q$, the extrapolated $\rho(1,0)$ values are
$0.0108659958109$, $\ldots8408$, $\ldots7471$, $0.0108659966856$;
\item for $S$, they are $0.0588056016021$, $\ldots6693$, $\ldots6722$,
$0.0588056001215$.
\end{itemize}
The last pair drifts by about $10^{-9}$. This is rounding error from the
double-precision matrix at $n=4000$, which iterative refinement of the solve
cannot remove. The spectral method (Section~\ref{sec:spectral}) confirms this:
for $Q$ the first three extrapolations err by $5.5\times10^{-12}$,
$3.5\times10^{-11}$ and $-5.8\times10^{-11}$, and the last by
$8.8\times10^{-10}$. For $S$ the corresponding errors are $-2.2\times10^{-11}$,
$+4.5\times10^{-11}$, $+4.8\times10^{-11}$ and $-1.50\times10^{-9}$. 
The quantity $M_n$ is variational, so its error is
quadratic in the error of the weights, and it is unaffected.

\emph{Enclosure width.} At $n=4000$ the widths are $4.07\times10^{-9}$ for
$Q$ and $3.24\times10^{-9}$ for $S$. Remark~\ref{rem:width} accounts for
them. For $Q$: $\rho=0.34163$ near the diagonal, where the speed is
$\ell_{\max}$, so $h_s=\ell_{\max}(\pi/4)/n=2.110\times10^{-4}$. This gives
$\rho h_s^2/4=3.80\times10^{-9}$, plus $2E=2.7\times10^{-10}$. For $S$: the same
computation gives $3.01\times10^{-9}$, plus $2E=2.3\times10^{-10}$. In every
row, $r_{\rm lo}=M_n-E$.

\subsection{Nystr\"om check}
With the method of Section~\ref{sec:nystrom} at $n=1000$:
\begin{center}\footnotesize
\begin{tabular}{@{}lcccc@{}}
\toprule
curve & smallest, next SV & $M_{\rm Nys}$ & potential spread & $\rho(1,0)$\\
\midrule
$Q$ & $3.835\times10^{-8}$, $2.00000001935$ & 1.33190059073 & $3.80\times10^{-8}$ & 0.0108659957129\\
$S$ & $3.170\times10^{-8}$, $2.00000003436$ & 1.30910277574 & $2.52\times10^{-8}$ & 0.0588056017391\\
\bottomrule
\end{tabular}
\end{center}
The kernel is numerically one-dimensional, as Theorem~\ref{thm:exist}(i)
predicts. The axis densities agree with the extrapolated discrete values to
about $10^{-10}$. The Nystr\"om and discrete density curves coincide to
plotting accuracy. For $Q$ the density rises from about $0.011$ at the axis to
about $0.342$ on the diagonal; for $S$ the rise is flatter, from about $0.059$
to about $0.284$.

\subsection{A spectrally accurate method}\label{sec:spectral}
For an analytic curve in polar form we can do much better than $O(n^{-2})$.

\emph{Factorization.} Let $\beta(\varphi)=r(\varphi)(\cos\varphi,\sin\varphi)$
with $r$ real analytic. Then
\[
|\beta(\varphi)-\beta(\psi)|=\Big|\sin\Big(\frac{\varphi-\psi}{2}\Big)\Big|\,
G(\varphi,\psi),\qquad G(\varphi,\varphi)=2\ell(\varphi),
\]
where $G$ is real analytic and positive. Indeed, the squared chord length
$|\beta(\varphi)-\beta(\psi)|^2$ is real analytic and vanishes to exactly
second order on the diagonal $\varphi=\psi$, with leading term
$\ell(\varphi)^2(\varphi-\psi)^2$. Therefore the quotient
\[
G(\varphi,\psi)^2=\frac{|\beta(\varphi)-\beta(\psi)|^2}
{\sin^2\!\big((\varphi-\psi)/2\big)}
\]
extends to a real-analytic function on $\Tor_\varphi^2$. It is positive off the
diagonal, by injectivity of $\beta$, and equals $4\ell(\varphi)^2>0$ on it.
Hence its positive square root $G$ is real analytic.

\emph{Exact integration of the singular factor.} Since
$\int_0^{2\pi}|\sin(x/2)|\cos kx\,dx=-\tfrac{4}{4k^2-1}$, we have
$|\sin\tfrac x2|=\tfrac2\pi-\tfrac4\pi\sum_{k\ge1}\tfrac{\cos kx}{4k^2-1}$. Take
nodes $t_j=j\pi/N$, $j=0,\dots,2N-1$. Interpolate $G(t_i,\cdot)\,w(\cdot)$ by
its trigonometric interpolant of degree $N$, where $w$ is the density per
$d\varphi$, and integrate against $|\sin|$ exactly. This gives
\[
U(t_i)\approx\sum_jR(t_i-t_j)\,G(t_i,t_j)\,w_j,\qquad
R(x)=\frac2N\Big[1-2\sum_{k=1}^{N-1}\frac{\cos kx}{4k^2-1}-\frac{\cos Nx}{4N^2-1}\Big].
\]
Here $\sum_jR(t_i-t_j)=4=\int_0^{2\pi}|\sin(x/2)|\,dx$. This is product
integration in the sense of \cite[Ch.~12]{Kr}. We solve $Ay=\one$ with
$A_{ij}=R(t_i-t_j)G(t_i,t_j)$, set $M=1/\big(\tfrac\pi N\sum_jy_j\big)$ and
$w=My$. The trapezoid mass is exact for trigonometric polynomials. By $D_4$
symmetry the unknowns reduce to the $N/4+1$ nodes in $[0,\pi/4]$. For the
circle $G\equiv2$, and the method is exact at every $N$. The computations use
$50$-digit fixed-precision arithmetic.

\begin{table}[h]
\centering\footnotesize
\caption{Spectral convergence for $Q$. The error of $M_N$ is $|M_N-M_{2N}|$;
	the error of $\rho(1,0)$ is relative to $N=512$.}
\label{tab:spectral}
\begin{tabular}{@{}rrlcc@{}}
\toprule
$N$ & unknowns & $M_N$ (40 digits) & error of $M_N$ & error of $\rho(1,0)$\\
\midrule
 16 &   5 & 1.331900649865767422126916078956011459438 & $4.14\times10^{-8}$  & $6.0\times10^{-5}$\\
 32 &   9 & 1.331900608492825724451759274280434641365 & $3.54\times10^{-15}$ & $1.7\times10^{-8}$\\
 64 &  17 & 1.331900608492822179489345249188228392796 & $4.97\times10^{-29}$ & $1.8\times10^{-15}$\\
128 &  33 & 1.331900608492822179489345249138577618344 & $<10^{-49}$          & $3.3\times10^{-29}$\\
256 &  65 & 1.331900608492822179489345249138577618344 & $<10^{-49}$          & $<10^{-30}$\\
512 & 129 & 1.331900608492822179489345249138577618344 & ---                  & ---\\
\bottomrule
\end{tabular}
\end{table}

\emph{Results for $Q$.}
\begin{itemize}
\item The circle check returned $M-4/\pi=0$ to $49$ digits.
\item Each doubling of $N$ doubles the number of correct digits of $M$; the
error is roughly $10^{-0.44N}$. From $N=128$ on, accuracy is limited by the
working precision.
\item Rerunning $N=512$ at $80$ digits changes nothing within $49$ digits.
\item The result lies inside the rigorous enclosure of Table~\ref{tab:Q}, and
differs from the discrete extrapolation $1.33190060849$ by $2.8\times10^{-12}$,
which is the rounding of the latter.
\end{itemize}
The values are
\[
M(Q)=1.33190\,06084\,92822\,17948\,93452\,49138\,57761\,83438\,59791\,6\ldots,
\]
\[
\rho(1,0)=0.010865995805441415750737684478\ldots,\qquad
\rho(\text{diagonal})=0.341633467616326609312405911379\ldots
\]
Both density values agree to the 30 digits shown at $N=256$ and $N=512$.
Evaluating the trigonometric interpolant of the density on a fine grid gives
its minimum, $0.010866$, at $\varphi=0$.

\emph{Rates.} For $Q$ the density converges like $10^{-0.22N}$ and $M$ like
$10^{-0.44N}$; for $S$ the rates are $10^{-0.235N}$ and $10^{-0.47N}$. That
$M$ converges at twice the rate of the density is expected: $M$ is a
stationary value of $I$ under the mass constraint
(Proposition~\ref{prop:signedeq}), so its error is roughly the square of the
error in the density. Indeed $\mathrm{err}_M(N)\approx\mathrm{err}_\rho(2N)$
for both curves. Trigonometric interpolation on $2N$ nodes of a function
analytic in the strip $|\operatorname{Im}\varphi|<w$ has error about
$e^{-wN}$, so the density rates correspond to $w\approx0.50$ for $Q$ and
$w\approx0.54$ for $S$. Both are narrower than the strip for $r$ alone, which
is $w=\tfrac12\operatorname{arccosh}2\approx0.658$ for both curves, because
$r_Q$ and $r_S$ are powers of the same function $\Sigma$, which vanishes where
$\sin2\varphi=\pm2$. We have not identified the nearer singularity, presumably
a complex zero of $|\beta(\varphi)-\beta(\psi)|^2$ off the diagonal.

\emph{Results for $S$.} The same method with $r=\Sigma^{-1/6}$
(\texttt{spectralRunS}, Appendix~\ref{app:sextic}) gives
Table~\ref{tab:spectralS}.

\begin{table}[h]
	\centering\footnotesize
	\caption{Spectral convergence for $S$. The error of $M_N$ is $|M_N-M_{2N}|$;
		the error of $\rho(1,0)$ is relative to $N=256$.}
	\label{tab:spectralS}
	\begin{tabular}{@{}rrlcc@{}}
		\toprule
		$N$ & unknowns & $M_N$ (40 digits) & error of $M_N$ & error of $\rho(1,0)$\\
		\midrule
		16 &  5 & 1.309102801687792377180345330026500082039 & $8.85\times10^{-9}$  & $2.3\times10^{-5}$\\
		32 &  9 & 1.309102792832879223312743762004836489992 & $1.90\times10^{-16}$ & $3.2\times10^{-9}$\\
		64 & 17 & 1.309102792832879033227862582257280695119 & $1.53\times10^{-31}$ & $8.4\times10^{-17}$\\
		128 & 33 & 1.309102792832879033227862582257127600734 & $<10^{-49}$          & $8.5\times10^{-32}$\\
		256 & 65 & 1.309102792832879033227862582257127600734 & ---                  & ---\\
		\bottomrule
	\end{tabular}
\end{table}

\begin{itemize}
	\item The circle check ($b=3$) returned $M-4/\pi=0$ to $49$ digits.
	\item The error of $M$ is roughly $10^{-0.47N}$. From $N=128$ on, accuracy is
	limited by the working precision: $M_{128}$ and $M_{256}$ agree to all $50$
	working digits.
	\item Rerunning $N=256$ at $80$ digits changes nothing within $10^{-49}$.
	\item The result lies inside the rigorous enclosure of Table~\ref{tab:S}
	($1.47\times10^{-9}$ above $r_{\rm lo}$ and $1.77\times10^{-9}$ below
	$r_{\rm hi}$). It differs from the discrete extrapolation $1.30910279283$ by
	$2.9\times10^{-12}$, which is the rounding of the latter.
\end{itemize}
The values are
\[
M(S)=1.30910\,27928\,32879\,03322\,78625\,82257\,12760\,07338\,52473\,9\ldots,
\]
\[
\rho(1,0)=0.058805601624060430733041904581\ldots,\qquad
\rho(\text{diagonal})=0.283885398520035387205276255031\ldots
\]
Both density values agree to the 30 digits shown at $N=128$ and $N=256$. At
every $N$ the smallest nodal density occurs at $\varphi=0$. We did not evaluate
the interpolant between nodes for $S$; given the margin $0.0588$ and the
smoothness of the density, we do not expect a smaller value there.

Against the spectral values, the four discrete $n^{-2}$ extrapolations of
$\rho(1,0)$ have errors $-2.2\times10^{-11}$, $+4.5\times10^{-11}$,
$+4.8\times10^{-11}$ and $-1.50\times10^{-9}$, and the Nystr\"om value has
error $+1.15\times10^{-10}$. This confirms that the drift in the last discrete
pair is rounding error at $n=4000$.

\emph{Higher accuracy.} For $D$ digits of $M$, take $N\approx2.4D$, rounded up
to a multiple of $4$, and working precision about $D+20$. Accept only digits on
which runs at $(N,\text{prec})$ and $(1.25N,\text{prec}+30)$ agree. The routine
\texttt{spectralRunP} in Appendix~\ref{app:quartic} builds the matrix in
parallel.

\subsection{Conclusions for $Q$ and $S$}

\begin{numresult}\label{num:QS}
For $Q$ and $S$, the signed equilibrium density is positive, with
\[
\min\rho(Q)=\rho(1,0)=0.0108659958\ldots,\qquad
\min\rho(S)=\rho(1,0)=0.0588056017\ldots
\]
Hence, by Theorem~\ref{thm:exist}(iv) and Proposition~\ref{prop:rend},
\[
r=\Mp=M,\ M(Q)=1.33190\,06084\,92822\,17948\ldots,\ M(S)=1.30910\,27928\,32879\,03322\ldots
\]
These statements are numerical, not proved. The margins exceed every observed
discretization change by more than seven orders of magnitude.
\end{numresult}

\begin{proposition}[Rigorous enclosures, modulo rounding]\label{prop:QSencl}
Assuming floating-point rounding is negligible, the $n=4000$ runs and
Proposition~\ref{prop:enclose} give, rounded outward,
\[
1.3319006065\le r(Q)\le1.3319006107,\
1.3319006067\le\Mp(Q)\le1.3319006147,\ M(Q)\ge1.3319006067,
\]
\[
1.3091027913\le r(S)\le1.3091027947,\
1.3091027914\le\Mp(S)\le1.3091027978,\ M(S)\ge1.3091027914.
\]
These do not assume $\Mp=M$.
\end{proposition}

\begin{remark}[Towards a proof]
To prove $\Mp=M$ for $Q$ or $S$, it would suffice to show
$\|\rho-\rho_N\|_\infty<\min\rho_N$ for some computed $\rho_N$. That needs an
a posteriori residual estimate together with a bound on
$\|T^{-1}\|$ for the operator of Theorem~\ref{thm:open}, Step~3. This is a
finite computation, which we have not carried out. Interval arithmetic would
also remove the rounding caveat in Proposition~\ref{prop:QSencl}.
\end{remark}

\section{Summary: proved versus numerical}\label{sec:summary}

\begin{center}\footnotesize
\begin{tabular}{@{}p{8.2cm}p{5.6cm}@{}}
\toprule
Statement & Status\\
\midrule
$M$ attained by unique $\rho\,ds$ on $C^2$ curves; $\Mp=M\iff\rho\ge0$ & Theorem~\ref{thm:exist}\\
Null-tangent flat point $\Rightarrow\Mp<M$ & Theorem~\ref{thm:flat}\\
$\Mp<M$ for $|x|^q+|y|^q=1$, $q>2$ (incl.\ $q=4,6$) & Corollary~\ref{cor:fermat}\\
$\Mp=M$ on an algebraic oval $\Rightarrow\kappa>0$ & Corollary~\ref{cor:algebraic}\\
$\Mp=M$ for polynomials near $(x^2+y^2)^m$; nearly circular ellipses & Theorem~\ref{thm:open}, Cor.~\ref{cor:nearcircle}\\
$\min U_\mu\le r\le\max U_\mu$; $r=M$ if $\Mp=M$ & Proposition~\ref{prop:rend}\\
Enclosures of $r$, $\Mp$ for $Q,S$ & Rigorous modulo rounding (Prop.~\ref{prop:QSencl})\\
$\Mp<M$ certified numerically for $x^4+y^4$ and $x^6+y^6$; $M-\Mp\approx0.0042338$, $0.0109621$ & Numerical (Sections~\ref{sec:expected}, \ref{sec:fermat6})\\
Sign pattern for Fermat curves & Conjecture~\ref{conj:sign}; supported for $q=4,6$\\
$\Mp=M$ and $r=M$ for $Q$ and $S$; values of $M$ & Numerical (Result~\ref{num:QS})\\
$O(n^{-2})$ convergence of the discrete scheme & Observed (Remark~\ref{rem:rates})\\
Critical aspect ratio $\lambda^*$ for ellipses & Open (Remark~\ref{rem:ellipses})\\
\bottomrule
\end{tabular}
\end{center}

\appendix
\section{Mathematica code: Fermat curves}\label{app:code}

\emph{Each appendix is a separate notebook, to be run from a fresh kernel
(\texttt{Quit[]} first).} Several function names (\texttt{setCurve},
\texttt{geometry}, \texttt{potential}, \texttt{nystromCheck},\ldots) are
reused across appendices with different arguments.

The functions correspond to the text as follows:
\texttt{dHat} is $\Dh$;
\texttt{signedEquilibrium} is Proposition~\ref{prop:discsigned};
\texttt{mplusActiveSet} is Algorithm~\ref{alg:as};
\texttt{upperBoundMplus} is $B_n$ (Theorem~\ref{thm:cert});
\texttt{"certificate"} is $C_n$;
\texttt{kHat} and \texttt{nystromCheck} are Section~\ref{sec:nystrom};
\texttt{flatPointDensity} evaluates $\rho$ at $(1,0)$.
\texttt{setCurve[p]} selects $x^{2p}+y^{2p}=1$; $p=2$ and $p=3$ give the two
Fermat curves of the title. Each run saves \texttt{fermat<2p>\_n<n>.m}. The 
reload-and-tabulate cell reloads the saved files and produces
Tables~\ref{tab:fermat4E}--\ref{tab:fermat4X} after \texttt{setCurve[2]}, and
Tables~\ref{tab:fermat6E}--\ref{tab:fermat6X} after \texttt{setCurve[3]}.

\begin{lstlisting}
(* ===== M vs M^+ on the Fermat curve x^(2p)+y^(2p)=1  (p=2 : x^4+y^4=1) ===== *)
SetSystemOptions["ParallelOptions" -> {"MKLThreadNumber" -> $ProcessorCount,
    "ParallelThreadNumber" -> $ProcessorCount}];

(* ---------- curve in polar form on the fundamental arc 0<=phi<=Pi/4 ---------- *)
setCurve[p_] := Module[{t},
  $pCurve = p; ClearAll[rS, r1S, r2S];
  rS[t_] = (Cos[t]^(2 p) + Sin[t]^(2 p))^(-1/(2 p));
  r1S[t_] = D[rS[t], t];
  r2S[t_] = D[rS[t], {t, 2}];];

d4 = N@Join[Table[RotationMatrix[k Pi/2], {k, 0, 3}],
     Table[RotationMatrix[k Pi/2] . {{1, 0}, {0, -1}}, {k, 0, 3}]];   (* d4[[1]] = identity *)

geometry[n_Integer] := Module[{phi, r, r1, r2, sp, T},
  phi = N[(Range[n] - 1/2) (Pi/4)/n];
  r = rS[phi]; r1 = r1S[phi]; r2 = r2S[phi]; sp = Sqrt[r^2 + r1^2];
  T = Transpose[{r1 Cos[phi] - r Sin[phi], r1 Sin[phi] + r Cos[phi]}]/sp;
  <|"phi" -> phi, "P" -> Transpose[{r Cos[phi], r Sin[phi]}], "T" -> T,
    "N" -> Transpose[{-T[[All, 2]], T[[All, 1]]}],          (* inward normal *)
    "kappa" -> (r^2 + 2 r1^2 - r r2)/sp^3, "ds" -> sp (Pi/4)/n|>];

pairData[P_, Q_] := {Outer[Subtract, P[[All, 1]], Q[[All, 1]]],
                     Outer[Subtract, P[[All, 2]], Q[[All, 2]]]};

dHat[P_] := Module[{acc = ConstantArray[0., {Length[P], Length[P]}], dx, dy},
  Do[{dx, dy} = pairData[P, P . Transpose[g]]; acc += Sqrt[dx^2 + dy^2], {g, d4}];
  (acc + Transpose[acc])/16];

(* ---------- signed problem:  Dh.v = lambda 1,  Total[v]=1 ---------- *)
signedEquilibrium[Dh_] := Module[{y = LinearSolve[Dh, ConstantArray[1., Length[Dh]]], v},
  v = y/Total[y]; <|"v" -> v, "M" -> v . Dh . v, "potentialMinMax" -> MinMax[Dh . v]|>];

(* ---------- positive problem: primal active set (exact for this concave QP) ---------- *)
mplusActiveSet[Dh_, maxIt_: 100000, tol_: 1.*^-12] :=
 Module[{n = Length[Dh], F, W, y, x, xs, neg, ratios, alpha, blk, U, lam, idx,
   it = 0, status = "maxIt"},
  F = Range[n];                                  (* warm start *)
  While[True, y = LinearSolve[Dh[[F, F]], ConstantArray[1., Length[F]]];
   neg = Pick[F, Sign[y], -1]; If[neg === {}, Break[]]; F = Complement[F, neg]];
  x = ConstantArray[0., n]; x[[F]] = y/Total[y];
  While[it++ < maxIt,
   y = LinearSolve[Dh[[F, F]], ConstantArray[1., Length[F]]];
   xs = ConstantArray[0., n]; xs[[F]] = y/Total[y];
   neg = Pick[F, Sign[xs[[F]]], -1];
   If[neg === {},
    x = xs; U = Dh . x; lam = x . U; W = Complement[Range[n], F];
    If[W === {}, status = "optimal"; Break[]];
    idx = W[[First@Ordering[U[[W]], -1]]];
    If[U[[idx]] <= lam + tol Abs[lam], status = "optimal"; Break[]];
    F = Sort@Append[F, idx],
    ratios = x[[neg]]/(x[[neg]] - xs[[neg]]); alpha = Min[ratios];
    blk = Pick[neg, Thread[ratios <= alpha (1 + 1.*^-12)]];
    x = x + alpha (xs - x); x[[blk]] = 0.; F = Complement[F, blk]]];
  U = Dh . x; lam = x . U;
  <|"v" -> x, "Mplus" -> lam, "support" -> F, "status" -> status,
    "iterations" -> it, "kktViolation" -> Max[U - lam]|>];

(* ---------- rigorous upper bound  M^+ <= 2 sup U_mu - I(mu) ---------- *)
potential[pts_, P_, v_, block_: 2000] := Join @@ Map[
   Function[B, Module[{acc = ConstantArray[0., Length[B]], dx, dy},
     Do[{dx, dy} = pairData[B, P . Transpose[g]]; acc += Sqrt[dx^2 + dy^2] . v, {g, d4}];
     acc/8]], Partition[pts, UpTo[block]]];

upperBoundMplus[geo_, v_, Dh_, refine_: 16] := Module[{n = Length[v], phif, rf, U, delta},
  phif = N@Subdivide[0, Pi/4, refine n]; rf = rS[phif];
  U = potential[Transpose[{rf Cos[phif], rf Sin[phif]}], geo["P"], v];
  (* max arclength step; factor 1.01 guards against the grid max of the speed
     underestimating its true max *)
  delta = 1.01 Max[Sqrt[rf^2 + r1S[phif]^2]] (Pi/4)/(refine n);
  2 (Max[U] + delta/2) - v . Dh . v];

(* ---------- main run (saves fermat<2p>_n<n>.m) ---------- *)
fermatRun[n_Integer, refine_: 16] := Module[{geo, Dh, sgn, pos, negIdx, ub, res},
  geo = geometry[n]; Dh = dHat[geo["P"]];
  sgn = signedEquilibrium[Dh]; pos = mplusActiveSet[Dh];
  negIdx = Flatten@Position[sgn["v"], _?Negative];
  ub = upperBoundMplus[geo, pos["v"], Dh, refine];
  res = <|"n" -> n, "m" -> 8 n, "M_n" -> sgn["M"], "Mplus_n" -> pos["Mplus"],
    "gap_n" -> sgn["M"] - pos["Mplus"], "MplusUpper" -> ub,
    "certificate" -> sgn["M"] - ub,                 (* > 0  ==>  M^+ < M *)
    "negativeSigned" -> negIdx,
    "negativePhiRange" -> If[negIdx === {}, {}, MinMax[geo["phi"][[negIdx]]]],
    "supportPlus" -> pos["support"], "status" -> pos["status"],
    "kktViolation" -> pos["kktViolation"], "phi" -> geo["phi"],
    "rhoSigned" -> sgn["v"]/(8 geo["ds"]), "rhoPlus" -> pos["v"]/(8 geo["ds"])|>;
  Put[res, "fermat" <> ToString[2 $pCurve] <> "_n" <> ToString[n] <> ".m"]; res];

(* ---------- continuum check: Nystrom for 2 rho + K rho = 0 ---------- *)
kHat[geo_] := Module[{P = geo["P"], T = geo["T"], Nn = geo["N"], kap = geo["kappa"],
   n, acc, dx, dy, f, Tu, Nu, K},
  n = Length[P]; acc = ConstantArray[0., {n, n}];
  Do[{dx, dy} = pairData[P, P . Transpose[d4[[k]]]]; f = Sqrt[dx^2 + dy^2];
   If[k == 1, f += IdentityMatrix[n]];
   Tu = (T[[All, 1]] dx + T[[All, 2]] dy)/f; Nu = (Nn[[All, 1]] dx + Nn[[All, 2]] dy)/f;
   K = (1 - Tu^2)/f + kap Nu;                       (* sigma^2/f - kappa sigma *)
   If[k == 1, K -= DiagonalMatrix[Diagonal[K]]]; acc += K, {k, 8}]; acc];

flatPointDensity[geo_, v_] := Module[{x0 = {1., 0.}, T0 = {0., 1.}, N0 = {-1., 0.}, k0, S = 0., d, f},
  k0 = (rS[0.]^2 + 2 r1S[0.]^2 - rS[0.] r2S[0.])/(rS[0.]^2 + r1S[0.]^2)^(3/2);
  Do[d = (x0 - #) & /@ (geo["P"] . Transpose[g]); f = Sqrt[Total[d^2, {2}]];
   S += (1 - ((d . T0)/f)^2)/f + k0 (d . N0)/f, {g, d4}];
  -(1/2) S . (v/8)];                                 (* rho at (1,0) *)

nystromCheck[n_Integer] := Module[{geo = geometry[n], ds, A, u, s, w, rho, U},
  ds = geo["ds"]; A = 2. IdentityMatrix[n] + (# ds & /@ kHat[geo]);
  {u, s, w} = SingularValueDecomposition[A];
  rho = w[[All, -1]]; rho = rho/(8 rho . ds);
  U = 8 dHat[geo["P"]] . (rho ds);
  <|"phi" -> geo["phi"], "rho" -> rho, "twoSmallestSV" -> Diagonal[s][[-2 ;;]],
    "M_nystrom" -> Mean[U], "potentialSpread" -> Max[U] - Min[U],
    "rhoAtFlatPoint" -> flatPointDensity[geo, 8 rho ds],
    "negativePhiRange" -> MinMax[Pick[geo["phi"], Sign[rho], -1]]|>];

(* ===================== RUN ===================== *)
setCurve[1];                     (* sanity check: circle, expect 4/Pi and no negatives *)
c = fermatRun[200]; {c["M_n"], c["Mplus_n"], N[4/Pi], c["negativeSigned"]}

setCurve[2];                     (* x^4 + y^4 = 1 ;  use setCurve[3] for x^6 + y^6 = 1 *)
results = fermatRun /@ {250, 500, 1000, 2000};
Dataset[KeyTake[#, {"m", "M_n", "Mplus_n", "gap_n", "MplusUpper", "certificate",
     "negativePhiRange", "status", "kktViolation"}] & /@ results]
nys = nystromCheck[1000];
KeyDrop[nys, {"phi", "rho"}]
With[{r = Last[results]},
 ListLinePlot[{Transpose[{r["phi"], r["rhoSigned"]}], Transpose[{r["phi"], r["rhoPlus"]}],
   Transpose[{nys["phi"], nys["rho"]}]}, GridLines -> {None, {0}},
  PlotLegends -> {"signed (discrete)", "positive (discrete)", "signed (Nystrom)"},
  AxesLabel -> {"\[Phi]", "\[Rho]"}]]

(* ----- optional: many small n in parallel (one MKL thread per kernel) ----- *)
LaunchKernels[];
DistributeDefinitions[setCurve, geometry, pairData, dHat, signedEquilibrium,
  mplusActiveSet, potential, upperBoundMplus, fermatRun, d4];
With[{p = $pCurve},          (* use the curve selected in the master kernel *)
ParallelEvaluate[setCurve[p]; SetSystemOptions["ParallelOptions" -> "MKLThreadNumber" -> 1]]];
ParallelMap[fermatRun, {250, 500, 750, 1000}, Method -> "FinestGrained"]

(* ===== reload-and-tabulate: reload saved runs and rebuild the tables at 12 digits ===== *)
(* requires the definitions above and setCurve[p] for the curve whose files are wanted *)
nf[expr_] := expr /. r_Real :> NumberForm[r, 12];

files = FileNames["fermat" <> ToString[2 $pCurve] <> "_n*.m", {Directory[], $HomeDirectory}];
res = SortBy[Get /@ files, #["n"] &];
res = DeleteDuplicatesBy[res, #["n"] &];         (* parallel run re-saved some n *)

sec8[r_] := Module[{ph = r["phi"], rs = r["rhoSigned"], rp = r["rhoPlus"], h, k, j},
  h = ph[[2]] - ph[[1]];
  k = Max[r["negativeSigned"]];                    (* last negative node *)
  j = Min[r["supportPlus"]];                       (* first support node *)
  <|"n" -> r["n"], "M_n" -> r["M_n"], "Mplus_n" -> r["Mplus_n"],
    "gap_n" -> r["gap_n"], "B_n" -> r["MplusUpper"], "C_n" -> r["certificate"],
    "n(gap-C)" -> r["n"] (r["gap_n"] - r["certificate"]),
    "#neg" -> Length[r["negativeSigned"]],
    "phiStar" -> ph[[k]] + h (-rs[[k]])/(rs[[k + 1]] - rs[[k]]),   (* linear interpolation *)
    "rho(phi1)" -> rs[[1]],
    "supp" -> MinMax[r["supportPlus"]], "#supp" -> Length[r["supportPlus"]],
    "phiB" -> ph[[j]] + h/2 - h rp[[j]]/rp[[j + 1]],    (* partly filled edge cell *)
    "status" -> r["status"], "kkt" -> r["kktViolation"]|>];

tab = sec8 /@ res;
Grid[Prepend[Values /@ tab, Keys[First[tab]]] // nf, Frame -> All, Alignment -> Right]

(* Observation (i): rigorous bounds from the finest run *)
With[{r = Last[res]},
 nf@<|"Mplus >=" -> r["Mplus_n"], "Mplus <=" -> r["MplusUpper"], "M >=" -> r["M_n"],
   "M - Mplus >=" -> r["certificate"]|>]
   
(* Observation (v): positive density just inside the support edge, positive and
signed densities on the diagonal (finest run) *)
With[{r = Last[res]},
nf@<|"rhoPlus(edge+1)" -> r["rhoPlus"][[Min[r["supportPlus"]] + 1]],
"rhoPlus(diagonal)" -> Last[r["rhoPlus"]],
"rhoSigned(diagonal)" -> Last[r["rhoSigned"]]|>]

(* Richardson extrapolation over the doubling runs n = 250, 500, 1000, 2000 *)
dbl  = Select[tab, MemberQ[{250, 500, 1000, 2000}, #["n"]] &];
rich[v_, ord_] := (2^ord Rest[v] - Most[v])/(2^ord - 1);      (* error ~ n^-ord, n doubling *)
nf@<|"M"          -> rich[Lookup[dbl, "M_n"], 2],
     "Mplus"      -> rich[Lookup[dbl, "Mplus_n"], 2],
     "gap"        -> rich[Lookup[dbl, "gap_n"], 2],
     "gap via C"  -> rich[rich[Lookup[dbl, "C_n"], 1], 2],   (* remove a/n, then b/n^2 *)
     "rho(1,0)"   -> rich[Lookup[dbl, "rho(phi1)"], 2]|>

(* Nystrom results are not saved: re-run *)
nys = nystromCheck[1000];
nf@KeyDrop[nys, {"phi", "rho"}]
\end{lstlisting}

\section{Mathematica code: the quartic $x^4+x^2y^2+y^4=1$}\label{app:quartic}

\texttt{setCurve[a]} selects $x^4+ax^2y^2+y^4=1$; $a=1$ is $Q$ and $a=2$ the
circle. \texttt{enclose} implements Proposition~\ref{prop:enclose}, with the
constants of Proposition~\ref{prop:constants}. \texttt{quarticRun} gives
Table~\ref{tab:Q}. \texttt{spectralRun} implements Section~\ref{sec:spectral}
and gives Table~\ref{tab:spectral}; \texttt{spectralRunP} is a parallel version
for high precision.

\begin{lstlisting}
(* ===== x^4 + x^2 y^2 + y^4 = 1 :  M^+ = M ?  and the rendezvous number r ===== *)
SetSystemOptions["ParallelOptions" -> {"MKLThreadNumber" -> $ProcessorCount,
    "ParallelThreadNumber" -> $ProcessorCount}];
nf[expr_] := expr /. x_Real :> NumberForm[x, 12];

(* ---------- curve x^4 + a x^2y^2 + y^4 = 1 (a=1 target, a=2 circle) ---------- *)
setCurve[a_] := Module[{t},
  $aCurve = a; ClearAll[rS, r1S, r2S];
  rS[t_] = (Cos[t]^4 + a Cos[t]^2 Sin[t]^2 + Sin[t]^4)^(-1/4);
  r1S[t_] = D[rS[t], t];
  r2S[t_] = D[rS[t], {t, 2}];
  {$lmax, $kmax} = Which[
    a === 1, N[{(4/3)^(1/4), 5/(Sqrt[2] 3^(3/4))}],   (* exact max speed, max curvature *)
    a === 2, {1., 1.},                                (* unit circle *)
    True, Print["no exact constants for a = ", a]; {$Failed, $Failed}];];

checkConstants[] := Module[{t = N@Subdivide[0, Pi/4, 20000], r, r1, r2, sp, ka},
  r = rS[t]; r1 = r1S[t]; r2 = r2S[t]; sp = Sqrt[r^2 + r1^2];
  ka = (r^2 + 2 r1^2 - r r2)/sp^3;
  <|"speedMax(grid)" -> Max[sp], "lmax" -> $lmax,
    "kappaMax(grid)" -> Max[ka], "kmax" -> $kmax, "kappaMin(grid)" -> Min[ka]|>];

d4 = N@Join[Table[RotationMatrix[k Pi/2], {k, 0, 3}],
     Table[RotationMatrix[k Pi/2] . {{1, 0}, {0, -1}}, {k, 0, 3}]];   (* d4[[1]] = identity *)

geometry[n_Integer] := Module[{phi, r, r1, r2, sp, T},
  phi = N[(Range[n] - 1/2) (Pi/4)/n];
  r = rS[phi]; r1 = r1S[phi]; r2 = r2S[phi]; sp = Sqrt[r^2 + r1^2];
  T = Transpose[{r1 Cos[phi] - r Sin[phi], r1 Sin[phi] + r Cos[phi]}]/sp;
  <|"phi" -> phi, "P" -> Transpose[{r Cos[phi], r Sin[phi]}], "T" -> T,
    "N" -> Transpose[{-T[[All, 2]], T[[All, 1]]}],
    "kappa" -> (r^2 + 2 r1^2 - r r2)/sp^3, "ds" -> sp (Pi/4)/n|>];

pairData[P_, Q_] := {Outer[Subtract, P[[All, 1]], Q[[All, 1]]],
                     Outer[Subtract, P[[All, 2]], Q[[All, 2]]]};

dHat[P_] := Module[{acc = ConstantArray[0., {Length[P], Length[P]}], dx, dy},
  Do[{dx, dy} = pairData[P, P . Transpose[g]]; acc += Sqrt[dx^2 + dy^2], {g, d4}];
  (acc + Transpose[acc])/16];

(* ---------- signed problem, with iterative refinement (32-digit residual) ---------- *)
residual32[Dh_, y_, blk_: 250] := Module[{y32 = SetPrecision[y, 32]},
  N[Join @@ Map[1 - SetPrecision[Dh[[#]], 32] . y32 &,
     Partition[Range[Length[Dh]], UpTo[blk]]]]];

signedEquilibrium[Dh_, steps_: 1] := Module[{ls = LinearSolve[Dh], y, v},
  y = ls[ConstantArray[1., Length[Dh]]];
  Do[y += ls[residual32[Dh, y]], {steps}];
  v = y/Total[y];
  <|"v" -> v, "M" -> 1/Total[y], "potentialMinMax" -> MinMax[Dh . v]|>];

(* ---------- positive problem (only needed if some signed weight is negative) ---------- *)
mplusActiveSet[Dh_, maxIt_: 100000, tol_: 1.*^-12] :=
 Module[{n = Length[Dh], F, W, y, x, xs, neg, ratios, alpha, blk, U, lam, idx,
   it = 0, status = "maxIt"},
  F = Range[n];
  While[True, y = LinearSolve[Dh[[F, F]], ConstantArray[1., Length[F]]];
   neg = Pick[F, Sign[y], -1]; If[neg === {}, Break[]]; F = Complement[F, neg]];
  x = ConstantArray[0., n]; x[[F]] = y/Total[y];
  While[it++ < maxIt,
   y = LinearSolve[Dh[[F, F]], ConstantArray[1., Length[F]]];
   xs = ConstantArray[0., n]; xs[[F]] = y/Total[y];
   neg = Pick[F, Sign[xs[[F]]], -1];
   If[neg === {},
    x = xs; U = Dh . x; lam = x . U; W = Complement[Range[n], F];
    If[W === {}, status = "optimal"; Break[]];
    idx = W[[First@Ordering[U[[W]], -1]]];
    If[U[[idx]] <= lam + tol Abs[lam], status = "optimal"; Break[]];
    F = Sort@Append[F, idx],
    ratios = x[[neg]]/(x[[neg]] - xs[[neg]]); alpha = Min[ratios];
    blk = Pick[neg, Thread[ratios <= alpha (1 + 1.*^-12)]];
    x = x + alpha (xs - x); x[[blk]] = 0.; F = Complement[F, blk]]];
  U = Dh . x; lam = x . U;
  <|"v" -> x, "Mplus" -> lam, "support" -> F, "status" -> status,
    "kktViolation" -> Max[U - lam]|>];

(* ---------- potential of the D4-invariant discrete measure, parallel over blocks ---------- *)
potBlock[B_, P_, v_] := Module[{acc = ConstantArray[0., Length[B]], dx, dy},
  Do[{dx, dy} = pairData[B, P . Transpose[g]]; acc += Sqrt[dx^2 + dy^2] . v, {g, d4}];
  acc/8];
potential[pts_, P_, v_, block_: 1000] :=
  Join @@ ParallelMap[potBlock[#, P, v] &, Partition[pts, UpTo[block]],
    Method -> "CoarsestGrained"];

(* ---------- rigorous enclosure:  min U - E <= r <= max U + E ,  M^+ <= 2(max U + E) - I ---------- *)
enclose[geo_, v_, R_: 8] := Module[{n = Length[v], phif, rf, U, E},
  If[OddQ[R] || Min[v] < 0, Return[$Failed]];     (* needs R even and a probability vector *)
  phif = N@Subdivide[0, Pi/4, R n];               (* contains every node and every midpoint *)
  rf = rS[phif];
  U = potential[Transpose[{rf Cos[phif], rf Sin[phif]}], geo["P"], v];
  E = ($lmax N[Pi/4]/(R n))^2 $kmax/8;            (* |U''| <= kmax between atoms *)
  <|"Umin" -> Min[U], "Umax" -> Max[U], "E" -> E|>];

(* ---------- main run; saves quartic_a<a>_n<n>.m ---------- *)
quarticRun[n_Integer, R_: 8, steps_: 1] := Module[{geo, Dh, sgn, rho, pos, Ip, enc, res},
  geo = geometry[n]; Dh = dHat[geo["P"]];
  sgn = signedEquilibrium[Dh, steps];
  rho = sgn["v"]/(8 geo["ds"]);
  pos = If[Min[sgn["v"]] > 0,      (* KKT with full support: signed optimum = positive optimum *)
    <|"v" -> sgn["v"], "Mplus" -> sgn["M"], "support" -> Range[n], "status" -> "signed>0"|>,
    mplusActiveSet[Dh]];
  Ip = pos["v"] . Dh . pos["v"];
  enc = enclose[geo, pos["v"], R];
  res = <|"n" -> n, "m" -> 8 n, "M_n" -> sgn["M"], "Mplus_n" -> pos["Mplus"],
    "gap_n" -> sgn["M"] - pos["Mplus"], "#neg" -> Count[sgn["v"], _?Negative],
    "#supp" -> Length[pos["support"]], "status" -> pos["status"],
    "rhoMin" -> Min[rho], "phiAtMin" -> geo["phi"][[First@Ordering[rho, 1]]],
    "rho(phi1)" -> First[rho], "rho(phiN)" -> Last[rho],
    "nodeSpread" -> Subtract @@ Reverse[sgn["potentialMinMax"]],
    "E" -> enc["E"], "rLo" -> enc["Umin"] - enc["E"], "rHi" -> enc["Umax"] + enc["E"],
    "rWidth" -> enc["Umax"] - enc["Umin"] + 2 enc["E"],
    "MplusLo" -> Ip, "MplusHi" -> 2 (enc["Umax"] + enc["E"]) - Ip,
    "phi" -> geo["phi"], "rho" -> rho|>;
  Put[res, "quartic_a" <> ToString[$aCurve] <> "_n" <> ToString[n] <> ".m"]; res];

(* ---------- Nystrom check of 2 rho + K rho = 0 ---------- *)
kHat[geo_] := Module[{P = geo["P"], T = geo["T"], Nn = geo["N"], kap = geo["kappa"],
   n, acc, dx, dy, f, Tu, Nu, K},
  n = Length[P]; acc = ConstantArray[0., {n, n}];
  Do[{dx, dy} = pairData[P, P . Transpose[d4[[k]]]]; f = Sqrt[dx^2 + dy^2];
   If[k == 1, f += IdentityMatrix[n]];
   Tu = (T[[All, 1]] dx + T[[All, 2]] dy)/f; Nu = (Nn[[All, 1]] dx + Nn[[All, 2]] dy)/f;
   K = (1 - Tu^2)/f + kap Nu;
   If[k == 1, K -= DiagonalMatrix[Diagonal[K]]]; acc += K, {k, 8}]; acc];

axisDensity[geo_, v_] := Module[{x0 = {1., 0.}, T0 = {0., 1.}, N0 = {-1., 0.}, k0, S = 0., d, f},
  k0 = (rS[0.]^2 + 2 r1S[0.]^2 - rS[0.] r2S[0.])/(rS[0.]^2 + r1S[0.]^2)^(3/2);
  Do[d = (x0 - #) & /@ (geo["P"] . Transpose[g]); f = Sqrt[Total[d^2, {2}]];
   S += (1 - ((d . T0)/f)^2)/f + k0 (d . N0)/f, {g, d4}];
  -(1/2) S . (v/8)];                                         (* rho at (1,0) *)

nystromCheck[n_Integer] := Module[{geo = geometry[n], ds, A, u, s, w, rho, U},
  ds = geo["ds"]; A = 2. IdentityMatrix[n] + (# ds & /@ kHat[geo]);
  {u, s, w} = SingularValueDecomposition[A];
  rho = w[[All, -1]]; rho = rho/(8 rho . ds);
  U = 8 dHat[geo["P"]] . (rho ds);
  <|"phi" -> geo["phi"], "rho" -> rho, "twoSmallestSV" -> Diagonal[s][[-2 ;;]],
    "M_nystrom" -> Mean[U], "potentialSpread" -> Max[U] - Min[U],
    "rhoAtAxis" -> axisDensity[geo, 8 rho ds], "minRho" -> Min[rho]|>];

(* ===================== RUN ===================== *)
LaunchKernels[]; DistributeDefinitions[potBlock, pairData, d4];

(* sanity check: a = 2 is the unit circle, where M = M^+ = r = 4/Pi *)
setCurve[2]; c = quarticRun[200];
nf@{c["M_n"] - N[4/Pi], c["rLo"] <= N[4/Pi] <= c["rHi"], c["rWidth"], c["#neg"]}

(* target: x^4 + x^2 y^2 + y^4 = 1 *)
setCurve[1]; nf@checkConstants[]
results = quarticRun /@ {250, 500, 1000, 2000, 4000};
keys = {"n", "M_n", "gap_n", "#neg", "#supp", "rhoMin", "phiAtMin", "rho(phiN)",
   "nodeSpread", "rLo", "rHi", "rWidth", "MplusLo", "MplusHi"};
Grid[Prepend[Lookup[#, keys] & /@ results, keys] // nf, Frame -> All, Alignment -> Right]

rich[v_, ord_] := (2^ord Rest[v] - Most[v])/(2^ord - 1);
nf@<|"M (n^-2)" -> rich[Lookup[results, "M_n"], 2],
     "M (n^-2 then n^-4)" -> rich[rich[Lookup[results, "M_n"], 2], 4],
     "rho(1,0) (n^-2)" -> rich[Lookup[results, "rho(phi1)"], 2],
     "rho(diagonal) (n^-2)" -> rich[Lookup[results, "rho(phiN)"], 2],
     "r enclosure (all n)" -> {Max[Lookup[results, "rLo"]], Min[Lookup[results, "rHi"]]}|>

nys = nystromCheck[1000]; nf@KeyDrop[nys, {"phi", "rho"}]

With[{r = Last[results]},
 ListLinePlot[{Transpose[{r["phi"], r["rho"]}], Transpose[{nys["phi"], nys["rho"]}]},
  PlotLegends -> {"signed (discrete, n=4000)", "signed (Nystrom, n=1000)"},
  AxesLabel -> {"\[Phi]", "\[Rho]"}, PlotRange -> {0, All}]]

(* ===== spectral method: kernel = |sin((phi-psi)/2)| G(phi,psi), |sin| integrated exactly ===== *)
spectralRun[a_, Nh_Integer, prec_: 50] /; Mod[Nh, 4] == 0 :=
 Block[{$MinPrecision = prec, $MaxPrecision = prec},      (* fixed-precision arithmetic *)
  Module[{pi = N[Pi, prec], c = (2 - a)/4, js = Range[0, 2 Nh - 1], t, S, r, rp, ell, B,
    ctab, kk, coef, Rvec, nfun = Nh/4 + 1, repList, orbits, mult, row, A, y, M, w},
   t = N[js, prec] pi/Nh;
   S = 1 - c Sin[2 t]^2;                                   (* cos^4 + a cos^2 sin^2 + sin^4 *)
   r = S^(-1/4); rp = (c/2) Sin[4 t] S^(-5/4); ell = Sqrt[r^2 + rp^2];
   B = Transpose[{r Cos[t], r Sin[t]}];
   (* product-integration weights R(d pi/Nh) *)
   ctab = Cos[t];
   kk = Range[Nh - 1]; coef = N[1/(4 kk^2 - 1), prec];
   Rvec = Table[(2/Nh) (1 - 2 ctab[[Mod[d kk, 2 Nh] + 1]] . coef - (-1)^d/(4 Nh^2 - 1)),
     {d, 0, 2 Nh - 1}];
   (* D4 orbits: node j is represented by k in 0..Nh/4 *)
   repList = With[{m = Mod[#, Nh/2]}, Min[m, Nh/2 - m]] & /@ js;
   orbits = Flatten[Position[repList, #]] & /@ Range[0, Nh/4];
   mult = Length /@ orbits;                                (* 4, 8, ..., 8, 4 *)
   (* reduced collocation rows at fundamental nodes i = 0..Nh/4 *)
   row[i_] := Module[{dist, s, G},
     dist = Sqrt[Total[(B - ConstantArray[B[[i + 1]], 2 Nh])^2, {2}]];
     s = Abs[Sin[(t[[i + 1]] - t)/2]];
     G = Table[If[j == i, 2 ell[[i + 1]], dist[[j + 1]]/s[[j + 1]]], {j, 0, 2 Nh - 1}];
     With[{f = Rvec[[Mod[i - js, 2 Nh] + 1]] G}, Total[f[[#]]] & /@ orbits]];
   A = Table[row[i], {i, 0, Nh/4}];
   y = LinearSolve[A, ConstantArray[1, nfun]];
   M = 1/((pi/Nh) mult . y);
   w = M y;                                                (* density per d(phi) *)
   <|"a" -> a, "N" -> Nh, "prec" -> prec, "M" -> M, "phi" -> t[[;; nfun]],
     "rho" -> w/ell[[;; nfun]],                            (* density per arclength *)
     "rhoAxis" -> w[[1]]/ell[[1]], "rhoDiag" -> w[[-1]]/ell[[nfun]],
     "wFull" -> w[[repList + 1]], "t" -> t|>]];

(* positivity between nodes: evaluate the trigonometric interpolant on a fine grid *)
rhoInterp[res_, nfine_: 4000] := Module[{Nh = res["N"], c = (2 - res["a"])/4, am, ph, wv, S, ell},
  am = Table[(If[m == 0 || 4 m == Nh, 1, 2]/(2 Nh)) Total[res["wFull"] Cos[4 m res["t"]]],
    {m, 0, Nh/4}];
  ph = N@Subdivide[0, Pi/4, nfine];
  wv = Cos[Outer[Times, ph, 4 Range[0, Nh/4]]] . N[am];
  S = 1 - c Sin[2 ph]^2;
  ell = Sqrt[S^(-1/2) + ((c/2) Sin[4 ph] S^(-5/4))^2];
  <|"minRho" -> Min[wv/ell], "phiAtMin" -> ph[[First@Ordering[wv/ell, 1]]]|>];

DistributeDefinitions[spectralRun];
N[spectralRun[2, 32, 50]["M"] - 4/Pi, 5]           (* circle: expect 0 *)

Ns = {16, 32, 64, 128, 256, 512};
runs = ParallelMap[spectralRun[1, #, 50] &, Ns, Method -> "FinestGrained"];
Put[runs, "spectral_a1.m"];
Ms = Lookup[runs, "M"];
TableForm[Transpose[{Ns, N[Ms, 40], Prepend[N[Abs[Differences[Ms]], 3], "-"]}],
  TableHeadings -> {None, {"N", "M_N", "|M_N - M_prev|"}}]
N[Last[Ms], 35]                                         (* r = M, if M^+ = M *)
N[spectralRun[1, 512, 80]["M"] - Last[Ms], 5]           (* rounding check *)
1.33190060660 <= Last[Ms] <= 1.33190061067              (* inside rigorous enclosure *)
N[Last[Ms] - 1.33190060849, 5]                          (* vs discrete extrapolation *)
N[Lookup[runs, "rhoAxis"], 30]
N[Lookup[runs, "rhoDiag"], 30]
rhoInterp[Last[runs]]                                   (* minRho at phi = 0 *)

(* ===== spectralRunP: parallel, fixed-precision version for high accuracy ===== *)
spRow[i_] := Block[{$MinPrecision = $sPrec, $MaxPrecision = $sPrec},
  Module[{n2 = 2 $sNh, js, idx, d, G},
   js = Range[0, n2 - 1]; idx = Mod[i - js, n2] + 1;
   d = Sqrt[Total[($sB - ConstantArray[$sB[[i + 1]], n2])^2, {2}]];
   G = d/$sS[[idx]];  G[[i + 1]] = 2 $sEll[[i + 1]];        (* diagonal limit of G *)
   With[{f = $sR[[idx]] G}, Total[f[[#]]] & /@ $sOrb]]];

spRvec[dd_] := Block[{$MinPrecision = $sPrec, $MaxPrecision = $sPrec},
  (2/$sNh) (1 - 2 $sC[[Mod[dd $sK, 2 $sNh] + 1]] . $sCoef - (-1)^dd/(4 $sNh^2 - 1))];

spectralRunP[a_, Nh_Integer, prec_] /; Mod[Nh, 4] == 0 :=
 Block[{$MinPrecision = prec, $MaxPrecision = prec},
  Module[{pi = N[Pi, prec], c = (2 - a)/4, js = Range[0, 2 Nh - 1], t, S, r, rp, ell,
    repList, nfun = Nh/4 + 1, mult, A, y, M, w},
   t = N[js, prec] pi/Nh;
   S = 1 - c Sin[2 t]^2; r = S^(-1/4); rp = (c/2) Sin[4 t] S^(-5/4);
   ell = Sqrt[r^2 + rp^2];
   $sPrec = prec; $sNh = Nh; $sB = Transpose[{r Cos[t], r Sin[t]}]; $sEll = ell;
   $sC = Cos[t]; $sK = Range[Nh - 1]; $sCoef = N[1/(4 $sK^2 - 1), prec];
   $sS = Abs[Sin[t/2]]; $sS[[1]] = 1;          (* |sin(d pi/(2N))|; d = 0 entry is a placeholder *)
   repList = With[{m = Mod[#, Nh/2]}, Min[m, Nh/2 - m]] & /@ js;
   $sOrb = Flatten[Position[repList, #]] & /@ Range[0, Nh/4];
   mult = Length /@ $sOrb;
   DistributeDefinitions[spRow, spRvec, $sPrec, $sNh, $sB, $sEll, $sC, $sK, $sCoef, $sS, $sOrb];
   $sR = ParallelTable[spRvec[dd], {dd, 0, 2 Nh - 1}, Method -> "CoarsestGrained"];
   DistributeDefinitions[$sR];
   A = ParallelTable[spRow[i], {i, 0, Nh/4}, Method -> "CoarsestGrained"];
   y = LinearSolve[A, ConstantArray[1, nfun]];
   M = 1/((pi/Nh) mult . y); w = M y;
   <|"a" -> a, "N" -> Nh, "prec" -> prec, "M" -> M,
     "rhoAxis" -> w[[1]]/ell[[1]], "rhoDiag" -> w[[-1]]/ell[[nfun]],
     "minRhoNodes" -> Min[w/ell[[;; nfun]]]|>]];

agree[x_, y_] := With[{d = Abs[x - y]},
   If[d == 0, Floor[Min[Precision[x], Precision[y]]], Floor[-Log10[d/Abs[x]]]]];

(* ---- example: 100 digits ---- *)
r1 = spectralRunP[1, 240, 120]; r2 = spectralRunP[1, 300, 150];
k = agree[r1["M"], r2["M"]]
Put[{r1, r2}, "spectral_a1_D100.m"];
N[r2["M"], k]
\end{lstlisting}

\section{Mathematica code: the sextic $x^6+2x^4y^2+2x^2y^4+y^6=1$}\label{app:sextic}

\emph{In a fresh kernel}, first evaluate the definitions of
Appendix~\ref{app:quartic} from \texttt{SetSystemOptions} through
\texttt{nystromCheck}, omitting \texttt{setCurve} and \texttt{quarticRun}. Then
evaluate the cells below. \texttt{setCurve[b]} selects
$x^6+y^6+b\,x^2y^2(x^2+y^2)=1$; $b=2$ is $S$ and $b=3$ the circle.
\texttt{sexticRun} gives Table~\ref{tab:S}.

\begin{lstlisting}
(* ===== x^6 + 2x^4y^2 + 2x^2y^4 + y^6 = 1 :  M^+ = M ?  and the rendezvous number r ===== *)
setCurve[b_] := Module[{t},
  $bCurve = b; ClearAll[rS, r1S, r2S];
  rS[t_] = (Cos[t]^6 + b Cos[t]^2 Sin[t]^2 (Cos[t]^2 + Sin[t]^2) + Sin[t]^6)^(-1/6);
  r1S[t_] = D[rS[t], t];
  r2S[t_] = D[rS[t], {t, 2}];
  {$lmax, $kmax} = Which[
    b === 2, N[{(4/3)^(1/6), (13/9) (3/4)^(1/6)}],   (* exact max speed, max curvature *)
    b === 3, {1., 1.},                               (* unit circle *)
    True, Print["no exact constants for b = ", b]; {$Failed, $Failed}];];

(* ---------- main run; saves sextic_b<b>_n<n>.m ---------- *)
sexticRun[n_Integer, R_: 8, steps_: 1] := Module[{geo, Dh, sgn, rho, pos, Ip, enc, res},
  geo = geometry[n]; Dh = dHat[geo["P"]];
  sgn = signedEquilibrium[Dh, steps];
  rho = sgn["v"]/(8 geo["ds"]);
  pos = If[Min[sgn["v"]] > 0,
    <|"v" -> sgn["v"], "Mplus" -> sgn["M"], "support" -> Range[n], "status" -> "signed>0"|>,
    mplusActiveSet[Dh]];
  Ip = pos["v"] . Dh . pos["v"];
  enc = enclose[geo, pos["v"], R];
  res = <|"n" -> n, "m" -> 8 n, "M_n" -> sgn["M"], "Mplus_n" -> pos["Mplus"],
    "gap_n" -> sgn["M"] - pos["Mplus"], "#neg" -> Count[sgn["v"], _?Negative],
    "#supp" -> Length[pos["support"]], "status" -> pos["status"],
    "rhoMin" -> Min[rho], "phiAtMin" -> geo["phi"][[First@Ordering[rho, 1]]],
    "rho(phi1)" -> First[rho], "rho(phiN)" -> Last[rho],
    "nodeSpread" -> Subtract @@ Reverse[sgn["potentialMinMax"]],
    "E" -> enc["E"], "rLo" -> enc["Umin"] - enc["E"], "rHi" -> enc["Umax"] + enc["E"],
    "rWidth" -> enc["Umax"] - enc["Umin"] + 2 enc["E"],
    "MplusLo" -> Ip, "MplusHi" -> 2 (enc["Umax"] + enc["E"]) - Ip,
    "phi" -> geo["phi"], "rho" -> rho|>;
  Put[res, "sextic_b" <> ToString[$bCurve] <> "_n" <> ToString[n] <> ".m"]; res];

(* ===================== RUN ===================== *)
LaunchKernels[]; DistributeDefinitions[potBlock, pairData, d4];

setCurve[3]; c = sexticRun[200];            (* unit circle *)
nf@{c["M_n"] - N[4/Pi], c["rLo"] <= N[4/Pi] <= c["rHi"], c["rWidth"], c["#neg"]}

setCurve[2]; nf@checkConstants[]
results = sexticRun /@ {250, 500, 1000, 2000, 4000};
keys = {"n", "M_n", "gap_n", "#neg", "#supp", "rhoMin", "phiAtMin", "rho(phiN)",
   "nodeSpread", "rLo", "rHi", "rWidth", "MplusLo", "MplusHi"};
Grid[Prepend[Lookup[#, keys] & /@ results, keys] // nf, Frame -> All, Alignment -> Right]

rich[v_, ord_] := (2^ord Rest[v] - Most[v])/(2^ord - 1);
nf@<|"M (n^-2)" -> rich[Lookup[results, "M_n"], 2],
     "rho(1,0) (n^-2)" -> rich[Lookup[results, "rho(phi1)"], 2],
     "rho(diagonal) (n^-2)" -> rich[Lookup[results, "rho(phiN)"], 2],
     "r enclosure (all n)" -> {Max[Lookup[results, "rLo"]], Min[Lookup[results, "rHi"]]}|>

nys = nystromCheck[1000]; nf@KeyDrop[nys, {"phi", "rho"}]

(* ===== spectral method for the sextic: r = S^(-1/6) ===== *)
spectralRunS[b_, Nh_Integer, prec_: 50] /; Mod[Nh, 4] == 0 :=
 Block[{$MinPrecision = prec, $MaxPrecision = prec},
  Module[{pi = N[Pi, prec], c = (3 - b)/4, js = Range[0, 2 Nh - 1], t, S, r, rp, ell, B,
    ctab, kk, coef, Rvec, nfun = Nh/4 + 1, repList, orbits, mult, row, A, y, M, w},
   t = N[js, prec] pi/Nh;
   S = 1 - c Sin[2 t]^2;
   r = S^(-1/6); rp = (c/3) Sin[4 t] S^(-7/6); ell = Sqrt[r^2 + rp^2];
   B = Transpose[{r Cos[t], r Sin[t]}];
   ctab = Cos[t]; kk = Range[Nh - 1]; coef = N[1/(4 kk^2 - 1), prec];
   Rvec = Table[(2/Nh) (1 - 2 ctab[[Mod[d kk, 2 Nh] + 1]] . coef - (-1)^d/(4 Nh^2 - 1)),
     {d, 0, 2 Nh - 1}];
   repList = With[{m = Mod[#, Nh/2]}, Min[m, Nh/2 - m]] & /@ js;
   orbits = Flatten[Position[repList, #]] & /@ Range[0, Nh/4];
   mult = Length /@ orbits;
   row[i_] := Module[{dist, s, G},
     dist = Sqrt[Total[(B - ConstantArray[B[[i + 1]], 2 Nh])^2, {2}]];
     s = Abs[Sin[(t[[i + 1]] - t)/2]];
     G = Table[If[j == i, 2 ell[[i + 1]], dist[[j + 1]]/s[[j + 1]]], {j, 0, 2 Nh - 1}];
     With[{f = Rvec[[Mod[i - js, 2 Nh] + 1]] G}, Total[f[[#]]] & /@ orbits]];
   A = Table[row[i], {i, 0, Nh/4}];
   y = LinearSolve[A, ConstantArray[1, nfun]];
   M = 1/((pi/Nh) mult . y); w = M y;
   <|"b" -> b, "N" -> Nh, "prec" -> prec, "M" -> M,
     "rhoAxis" -> w[[1]]/ell[[1]], "rhoDiag" -> w[[-1]]/ell[[nfun]],
     "minRhoNodes" -> Min[w/ell[[;; nfun]]]|>]];

DistributeDefinitions[spectralRunS];
N[spectralRunS[3, 32, 50]["M"] - 4/Pi, 5]                 (* circle: expect 0 *)
runsS = ParallelMap[spectralRunS[2, #, 50] &, {16, 32, 64, 128, 256}];
Put[runsS, "spectral_b2.m"];
N[Lookup[runsS, "M"], 45]
N[spectralRunS[2, 256, 80]["M"] - Last[runsS]["M"], 5]    (* rounding check *)
N[Lookup[runsS, "rhoAxis"], 30]
\end{lstlisting}

\subsection*{Acknowledgement}
Anthropic Claude Opus 5.5 played a crucial role in turning 
my conjectures into theorems: to say that the AI model merely ``assisted'' 
would be an understatement.  It performed an absolutely essential research 
role throughout every aspect of the paper.  No AI funding whatsoever for 
this study was received.  My interest in maximal energy began years ago 
(\cite{F3}).



\begin{thebibliography}{99}
\bibitem{F} S. Finch, When positivity matters: maximal distance integrals on
curves and surfaces, arXiv:2611.31045 (2026).
\bibitem{F2} S. Finch, When positivity matters II: Reuleaux triangle, 
arXiv:2612.01755 (2026).
\bibitem{F3}  S. Finch, \emph{Mathematical Constants II}, Cambridge Univ.\ 
Press, 2019; \S3.12, Electrical capacitance.
\bibitem{AS} R. Alexander and K. B. Stolarsky, Extremal problems of distance
geometry related to energy integrals, \emph{Trans. Amer. Math. Soc.} 193 (1974) 1--31.
\bibitem{Bj} G. Bj\"orck, Distributions of positive mass, which maximize a
certain generalized energy integral, \emph{Ark. Mat.} 3 (1956) 255--269.
\bibitem{Bl} W. Blaschke, \emph{Kreis und Kugel}, Veit, Leipzig, 1916; $2^{\text{nd}}$ ed.,
de Gruyter, Berlin, 1956.
\bibitem{dC} M. P. do Carmo, \emph{Differential Geometry of Curves and Surfaces},
Prentice-Hall, 1976.
\bibitem{Gr} O. Gross, The rendezvous value of a metric space, in
\emph{Advances in Game Theory}, Ann. of Math. Stud. 52, Princeton Univ. Press,
1964, pp.~49--53.
\bibitem{Kr} R. Kress, \emph{Linear Integral Equations}, $3^{\text{rd}}$ ed., Springer, 2014.
\bibitem{NW} J. Nocedal and S. J. Wright, \emph{Numerical Optimization}, 2nd ed.,
Springer, 2006.
\bibitem{Sch} I. J. Schoenberg, Metric spaces and positive definite functions,
\emph{Trans. Amer. Math. Soc.} 44 (1938) 522--536.
\bibitem{SR} G. J. Sz\'ekely and M. L. Rizzo, Energy statistics: a class of
statistics based on distances, \emph{J. Statist. Plann. Inference} 143 (2013) 1249--1272.
\end{thebibliography}
\end{document}